\documentclass[11pt, reqno]{amsart}
\usepackage{lipsum}
\usepackage{a4wide}
\usepackage{amssymb}
\usepackage{amsmath}
\usepackage{amsthm}
\usepackage{tikz}
\usepackage{amscd}
\usepackage{hyperref}
\usepackage{enumitem}
\hypersetup{colorlinks,linkcolor={blue},citecolor={blue},urlcolor={blue}}
\usepackage{color}
\theoremstyle{plain}
\usepackage[margin=2.5cm]{geometry}
\numberwithin{equation}{section}
\newcommand{\Trd}{\mathrm{Tr}_{D/F}}
\newcommand{\Nrd}{\mathrm{Nr}_{D/F}}

\newcommand{\id}{\operatorname{id}}

\newcommand{\ind}{\operatorname{ind}}

\newtheorem{theorem}{Theorem}[section]
\newtheorem{corollary}[theorem]{Corollary}
\newtheorem{lemma}[theorem]{Lemma}
\newtheorem{remark}[theorem]{Remark}
\newtheorem{proposition}[theorem]{Proposition}

\title{Twisted Jacquet modules of Speh representations of ${\rm GL}_2(D)$: the
cubic case.}
\author{Santosh Nadimpalli}
\address{Department of Mathematics and Statistics,
		Indian Institute of Technology Kanpur, Kanpur - 208016, India}
\email{nsantosh@iitk.ac.in}
\author{P. Narayanan}
\address{Department of Mathematical Sciences, Indian Institute of Science Education and Research, Mohali - 140306, India}
\email{nrynnp@gmail.com}
\author{Mihir Sheth}
\address{Department of Mathematical Sciences, Indian Institute of Science Education and Research, Mohali - 140306, India}
\email{mihirsheth@iisermohali.ac.in}
\date{\today}

\begin{document}
\begin{abstract}
Let $D$ be a cubic division algebra over a non-Archimedean local field $F$ of characteristic different from $3$. We completely determine the twisted Jacquet modules of infinite-dimensional Speh representations of $\mathrm{GL}_2(D)$ as $D^\times$-representations. In particular, our results show that they are irreducible. Our methods involve computations of twisted Jacquet modules for the split $\mathrm{GL}_6/F$, the use of the standard intertwining operator, character comparison between split and non-split groups via the Jacquet--Langlands correspondence when $\mathrm{char}(F)=0$, and the Tate cohomology techniques of Treumann--Venkatesh for $F$ of positive characteristic.
\end{abstract}
\maketitle

\tableofcontents

\section{Introduction}
Representations of reductive $p$-adic groups are typically infinite-dimensional and yet various
invariants arising from harmonic analysis on
such groups give substitutes for the notion of dimension.
A prominent example of such an invariant is
the formal degree of a discrete series representation. A conjecture of
Hiraga, Ichino and Ikeda expresses it in terms of the Langlands
parameter of the representation (see \cite{formal_jams}).
Harish--Chandra developed the theory of characters
of irreducible representations of $p$-adic groups
and showed that there exists a
conjugation-invariant locally constant function on the set of regular
semisimple elements of a $p$-adic group which behaves like the
character of a finite-dimensional representation
(see \cite{admissible_dist}).  Harish--Chandra
showed that near the identity these characters are linear combinations of
Fourier transforms of nilpotent orbital integrals. The coefficients
in these character expansions are very hard to compute
(see \cite{MR1303604}). Using the closure relations among the nilpotent
orbits, we get a partial order on the terms in the character expansion.
For a unitary cuspidal representation, the coefficient of the zero
orbit is proportional to the formal degree. The coefficients of the
maximal orbits are related to the dimensions of degenerate Whittaker
models, which are certain twisted Jacquet modules of representations of $p$-adic groups.
So, it may be reasonable to expect that the
coefficients of the maximal orbits be related
to the $L$-parameter of the representation. We provide some evidence
for this for Speh representations of ${\rm GL}_2(D)$.

In this
article, we determine the twisted Jacquet modules for Speh
representations of ${\rm GL}_2(D)$, where $D$ is a division algebra
of degree $3$ over a non-Archimedean local field $F$ with characteristic
not equal to $3$.
The twisted Jacquet modules of
Speh representations of ${\rm GL}_2(D)$
have been long studied in various contexts.
To begin with, when $D$ is quaternionic (i.e., when $D$ is of degree $2$),
the twisted Jacquet module of an infinite-dimensional Speh representation
is one-dimensional. This is similar to the classical multiplicity one theorem
for the non-degenerate Whittaker model of a generic representation
of a quasi-split reductive $p$-adic group.
The quaternionic case is a part of the GGP conjectures for the pair
$({\rm SO}_6, {\rm SO}_3)$.
In this
article, when $D$ is a cubic division algebra, i.e., when the
degree
of $D$ is $3$, we prove that the twisted Jacquet module of
any infinite-dimensional
Speh representation is irreducible
for the diagonal action of $D^\times$.
When $D$ is a division algebra of degree $d>3$, one does not
expect the twisted Jacquet module of a Speh representation
of ${\rm GL}_2(D)$ to be irreducible.
This makes the cases $d=2,3$ very special.

As we now describe our main
results, the reader will notice some
cubic phenomena or coincidences
for ${\rm GL}_3$ which make many of our results
possible for Speh representations of ${\rm GL}_6$
and its inner forms. 
Let $\tau$ be an irreducible smooth representation of
$D^\times$, where $D$ is a division algebra of degree $d$ over a non-Archimedean
local field $F$. We write $\nu_D(x)=|x|_D=|{\rm Nr}_{D/F}(x)|_F$ for $x\in D^\times$.
There exists a unique positive real number $s_\tau$ such that the
induced representation $\tau\nu_D^{-
s_\tau/2}\times\tau\nu_D^{s_\tau/2}$
of ${\rm GL}_2(D)$ is reducible. It has length $2$ with a unique
irreducible quotient and a unique irreducible subrepresentation.
The latter is called the Speh representation and we denote it by ${\rm Sp}(\tau)$.
The unique irreducible quotient of $\tau\nu_D^{-s_\tau/2}\times\tau\nu_D^{s_\tau/2}$
is called the
generalised Steinberg representation and it
is denoted by ${\rm St}(\tau)$.
Let $N_D$ be the group of matrices
$$\left\{n(x)=\begin{pmatrix}1&x\\0&1\end{pmatrix}:x\in D\right\},$$
and let $\psi_D:N_D\rightarrow \mathbb{C}^\times$ be the
character $\psi_D(n(x))=\psi_0({\rm Tr}_{D/F}(x))$. Here ${\rm
  Tr}_{D/F}$ is the reduced trace and
  $\psi_0$ is some fixed non-trivial
  character of $F$. For any smooth representation of
${\rm GL}_2(D)$, the space of $(N_D, \psi_D)$-coinvariants is a
representation of $D^\times$ embedded in ${\rm GL}_2(D)$ by $a\mapsto{\rm diag}(a,a)$.
The functor sending a smooth
representation $V$ of $N_D$ to its $(N_D, \psi_D)$-coinvariants
$V_{N_D,\psi_D}$ is exact. Since
$(\tau\nu_D^{-s_\tau/2}\times\tau\nu_D^{s_\tau/2})_{N_D,\psi_D}$
is isomorphic to $\tau\otimes\tau$ as a $D^\times$-representation, we have
 \begin{equation}\label{intro_sp_st_spliting}
     0\rightarrow {\rm Sp}(\tau)_{N_D, \psi_D}
 \rightarrow \tau\otimes \tau\rightarrow {\rm St}(\tau)_{N_D, \psi_D}
 \rightarrow 0.
 \end{equation}
 It is therefore natural to ask which summands of the
 tensor product $\tau\otimes\tau$ belong to ${\rm Sp}(\tau)_{N_D,
   \psi_D}$. This question was raised by D.~Prasad in his
   work on self-dual representations
   of $D^\times$ (see
   \cite[Remark~7, p.~92]{dipendra_division_jnt}),
   and it also appeared in the work of Henniart and Vign\'eras
   while studying the restriction of representations of ${\rm GL}_n(D)$
    to small compact open subgroups (see \cite[Section 12.4]{henniart_vigneras_glnd}).
    When $d=2$ and $\dim\tau>1$, it was conjectured by D.~Prasad that
 ${\rm Sp}(\tau)_{N_D,
   \psi_D}$ is isomorphic to
 $\omega_\tau\circ
 {\rm Nr}_{D/F}$ as a $D^\times$-representation
 (see \cite{Prasad2001}). This conjecture follows from
 the work of  Gan--Takeda on Shalika models
 (see \cite[Theorem 8.6]{Gan_takeda_shalika}) and some observations
 on the leading coefficients of the character expansion of ${\rm Sp}(\tau)$
 by D.~Prasad (see \cite[Theorem 3.1]{sheth-nadimpalli}). The first and third
 authors investigated this question when $\tau$ is of depth zero in
 \cite{sheth-nadimpalli}.
 When $d=3$, we prove the following theorem.
 \begin{theorem}\label{main_theorem}
   Let $F$ be a non-Archimedean local field whose
   characteristic is not $3$. Let $D$ be a division algebra
   over $F$ of degree
   $3$, and let $\tau$ be an irreducible smooth representation of
   $D^\times$ with ${\rm dim}(\tau)>1$. As a $D^\times$-representation,
   the twisted Jacquet module ${\rm Sp}(\tau)_{N_D, \psi_D}$ is
   isomorphic to $(\omega_\tau\circ{\rm Nr}_{D/F})\otimes\tau^\vee$, where
   $\tau^\vee$ is the dual of $\tau$.
 \end{theorem}
 The proof of this theorem is completely local
 when the residue 
 characteristic is not equal to $3$.
 We will now
 explain the main steps in the proof. In
Section \ref{split_case}, we prove the irreducibility of
the twisted Jacquet module of the Speh representation for the split
group ${\rm GL}_6(F)$. The results of this section
are proved for any non-Archimedean local field $F$
and also for finite fields. To explain this, let $\delta$ be a cuspidal
representation of ${\rm GL}_n(F)$ and let $\Delta$ be the segment
$[\delta\nu_F^{-1/2}, \delta\nu_F^{1/2}]$. Let
$N$ be the unipotent radical of a parabolic subgroup $P$ consisting of
block upper triangular matrices of type
$(n,n)$, and let $M$ be the Levi subgroup consisting of block
diagonal matrices in
$P$. Let $\psi(n(X))=\psi_0({\rm Tr}(X))$, where $X$ is the upper right block of $n(X)\in N(F)$. The stabilizer of $\psi$ in $M(F)$ is $M_0(F)$, where
$$M_0=\left\{\begin{pmatrix}g&0\\0&g\end{pmatrix}
    :g\in {\rm GL}_n\right\}.$$
    When $n=3$,
  we will show in Proposition
  \ref{speh_mirabolic_irr} that $Z(\Delta)_{N(F), \psi}$ is an irreducible
  cuspidal representation of $M_0(F)$. Although we do not include
  a proof, the same methods show that, for $F$ a non-Archimedean
  local field and $n>3$, the ${\rm GL}_n(F)$-representation
  $Z(\Delta)_{N(F), \psi}$ is of infinite length.

  In Section \ref{section:finite_fields_case}, we consider the twisted
  Jacquet module of the finite field analogue of $Z(\Delta)$.
  Let $\delta$ be a cuspidal representation of ${\rm GL}_3(\mathbb{F}_q)$.
The induced representation $\delta\times \delta$ of ${\rm GL}_6(\mathbb{F}_q)$
has two irreducible constituents. The generic constituent is denoted by
${\rm St}(\delta)$, the generalised Steinberg representation, and the non-generic constituent is
denoted by ${\rm Sp}(\delta)$. Using Proposition
  \ref{speh_mirabolic_irr} of Section \ref{split_case}, we get that
${\rm Sp}(\delta)_{N(\mathbb{F}_q), \psi}$ is an irreducible cuspidal
representation of $M_0(\mathbb{F}_q)$. We then compute the
character of this representation on an elliptic element using the work of D.~Prasad on
degenerate Whittaker models \cite{dp_imrn_degenerate}--especially
 the formula for the $(N(\mathbb{F}_q), \psi)$
coinvariants of the virtual representation $R_{T, \theta}$, when $T$ is the
Coxeter torus and $\theta$ is any character, to show the following theorem. Even for finite field,
one notices a certain special cubic identity 
\eqref{finite_field_special_id}.
\begin{theorem}
    Let $\delta$ be a cuspidal representation of ${\rm GL}_3(\mathbb{F}_q)$.
    Let ${\rm Sp}(\delta)$ be the non-generic subrepresentation of
    the induced representation $\delta\times \delta$ of ${\rm GL}_6(\mathbb{F}_q)$.
    We show that ${\rm Sp}(\delta)_{N(\mathbb{F}_q), \psi}$ is isomorphic to
    $(\omega_\delta\circ {\rm det})\otimes \delta^\vee$.
\end{theorem}

In Section \ref{section_intertwining_operators}, we begin with a review of
the standard intertwining operator
$$M(s) :\tau\nu_D^{s/2}\times \tau\nu_D^{-s/2}
\rightarrow \tau\nu_D^{-s/2}\times \tau\nu_D^{s/2},$$
where $(\tau, W)$ is an irreducible unitary
representation of $D^\times$. Let
$s_\tau>0$ be the reducibility point.  We derive a formula for the
transformation $M(s)_{N_D, \psi_D}$,
induced by $M(s)$, from the twisted Jacquet module of
$\tau\nu_D^{s/2}\times \tau\nu_D^{-s/2}$
 to that of  $\tau\nu_D^{-s/2}\times \tau\nu_D^{s/2}$. Once we identify both these
 twisted Jacquet modules with $\tau\otimes\tau$,
we have, for ${\rm Re}(s)>0$,
\begin{equation}\label{intro_tjm_int}
M(s)_{N_D, \psi_D}(u\otimes v)=\int_{\mathfrak{p}_D^{-M}\setminus\{0\}}
\psi(-x)|x|_D^{s-d}\tau(x^{-1})v\otimes \tau(-x)u\,dx,
\ u, v\in W,
\end{equation}
for some integer $M$ depending on the conductor of
$\tau$.
Since the induced representations $\tau\nu_D^{s/2}\times \tau\nu_D^{-s/2}$
for $0<s<s_\tau$ are in the complementary series,
the eigenvalues of the operator \eqref{intro_tjm_int}
are non-zero real numbers of the same sign.
Using some special conjugation relations (Lemma
\ref{lemma: special_conjugations}) for
cubic division algebras, we show that, at the reducibility point $s_\tau$,
$${\rm Tr}\bigl(e_{(\omega_\tau\circ{\rm Nr}_{D/F})\otimes\tau^\vee}\circ M(s_\tau)_{N_D, \psi_D}\bigr)
={\rm Tr}(M(s_\tau)_{N_D, \psi_D}),$$
where $e_{(\omega_\tau\circ{\rm Nr}_{D/F})\otimes\tau^\vee}$
is the projection operator on the
isotypic component of
$(\omega_\tau\circ{\rm Nr}_{D/F})\otimes\tau^\vee$.
Using this sign property, we
get that the representation ${\rm Sp}(\tau)_{N_D, \psi_D}$
is isomorphic to $\bigl((\omega_\tau\circ {\rm Nr}_{D/F})\otimes \tau^\vee\bigr)^{\oplus m}$,
for some $m>0$.
We need the fact that the characteristic of $F$ is not equal
to $3$ for conjugation relations in Lemma
\ref{lemma: special_conjugations} for
cubic division algebras.
The rest of the paper is concerned with proving that $m=1$ and lifting
the result to the split case via Jacquet--Langlands character comparison.

In Section \ref{section_character_comparisions}, we assume that
$F$ is a $p$-adic field with $p\neq2$. Let $\delta$ be the Jacquet--Langlands
transfer of an irreducible smooth representation $\tau$ of $D^\times$
with ${\rm dim}(\tau)>1$. Note that $\delta$ is cuspidal. With the notation
as above, we show that the characters of ${\rm Sp}(\tau)_{N_D, \psi_D}$
and $Z(\Delta)_{N, \psi}$ are equal on matching
elliptic regular  elements
of $D^\times$ and ${\rm GL}_3(F)$.
From the irreducibility result of Section
\ref{split_case}, we get that ${\rm Sp}(\tau)_{N_D, \psi_D}$
is irreducible and hence obtain a proof of Theorem \ref{main_theorem} in this case.
At the same time, we obtain the following theorem for $p\neq 2,3$. Although $p=2$ case can be proved 
using some modifications indicated in \cite{sandeep_p_2}. 
\begin{theorem}\label{main_theorem_split_case}
Let $F$ be a $p$-adic field.
Let $\delta$ be a cuspidal representation of ${\rm GL}_3(F)$.
Let $\Delta$ be the segment $[\delta\nu_F^{-1/2}, \delta\nu_F^{1/2}]$.
The twisted Jacquet module $Z(\Delta)_{N, \psi}$ is isomorphic to
$(\omega_\delta\circ{\rm det})\otimes\delta^\vee$ as a ${\rm GL}_3(F)$-representation.
\end{theorem}
In Section \ref{section_tate_cohomology},
we use the Tate cohomology techniques
introduced by Treumann and Venkatesh in the theory of modular
representations of $p$-adic groups to show that ${\rm Sp}(\tau)_{N_D, \psi_D}$
is irreducible for all non-Archimedean local fields
whose residue characteristic is not $3$. In particular, this covers the
case of local function fields of characteristic different from $3$. This proves Theorem
\ref{main_theorem} completely. Although the Tate cohomology techniques
can be used to identify the mod-$3$ reduction of $Z(\Delta)_{N, \psi}$, they
do not determine this representation completely. Thus, it remains to
establish Theorem \ref{main_theorem_split_case} when $F$ is a local function
field.

In Section \ref{global_case}, we prove the global
analogue of Theorem
\ref{main_theorem_split_case}. Let $F$ be a number
field and let $\mathbb{A}_F$ be the ring of
ad\`eles of $F$. Let
$\psi_0$ be a non-trivial
additive character of $\mathbb{A}_F/F$, and let
$\psi:N(\mathbb{A}_F)\rightarrow\mathbb C^\times$ be the character sending
$n(X)$ to $\psi_0({\rm Tr}(X))$. For an automorphic
form $\varphi$ on ${\rm GL}_6(\mathbb{A}_F)$
we denote by $\varphi_{N, \psi}$ the function
$$\varphi_{N, \psi}(g)=\int_{N(\mathbb{A}_F)/N(F)}
\varphi\left(n\begin{pmatrix}g&0\\0&g\end{pmatrix}
\right)\psi^{-1}(n)\,dn,\ g\in {\rm GL}_3(\mathbb{A}_F).$$
Let $\sigma$ be a cuspidal automorphic representation of
${\rm GL}_3(\mathbb A_F)$ with central character $\omega_\sigma$.
Let $u(\sigma,2)$ be the Speh representation associated with $\sigma$.
We will use the results of Gan--Ginzburg on
Whittaker reductions of
universal enveloping algebras to
first show that $\varphi_{N, \psi}$ is
an automorphic form for $\varphi\in u(\sigma,2)$. Again, we will see that these Speh representations $u(\sigma, 2)$ of
 ${\rm GL}_6$ are very special. In 
general Fourier coefficients of automorphic 
forms need not be automorphic, even if 
the stabilizer of the character on the unipotent in 
question is 
reductive. 
Let $J(\sigma)=\{\varphi_{N,\psi}:\varphi\in u(\sigma,2)\}$.
Using the unramified computation and multiplicity one
theorems, we prove the following theorem.
\begin{theorem}
    The automorphic representation $J(\sigma)$ of ${\rm GL}_3(\mathbb{A}_F)$ is isomorphic to
    $\sigma^\vee\otimes(\omega_\sigma\circ {\rm det})$.
\end{theorem}
Although some of our local results can be deduced from
the above result, we want to use simpler local methods to
obtain them. In particular, our proofs for ${\rm GL}_2(D)$,
where $D$ is a division algebra of degree $3$, are
completely local and use intertwining
operators and complementary series.

We end this introduction by proposing a striking similarity between
$\wedge^k\mathbb{C}^n$ and $Z(\Delta_k)_{N_k, \psi_k}$,
where $\Delta_k$ is the segment
$$[\delta\nu_F^{-(k-1)/2},\dots, \delta
\nu_F^{(k-1)/2}],$$
of length $k$ on a cuspidal representation
$\delta$ of ${\rm GL}_n(F)$ with trivial
central character. Let $N_{k}$ be the unipotent
radical of a parabolic subgroup of type
$(n,n,\dots, n)$ of ${\rm GL}_{nk}(F)$,
and let $\psi_k$ be a generic character of $N_k(F)$.
For $1\leq k<n$, we propose that there is a perfect
${\rm GL}_n(F)$-equivariant pairing
$$Z(\Delta_k)_{N_k(F), \psi_k}\times
Z(\Delta_{n-k})_{N_{n-k}(F), \psi_{n-k}}\rightarrow
\mathbb{C}.$$
Such a pairing is natural to expect from the highest Whittaker model of $Z(\Delta_n)$.
For $n=4$ and $k=2$, we expect that the ${\rm GL}_4(F)$-representation
$Z(\Delta_2)_{N_2(F), \psi_2}$ is multiplicity-free, i.e.,
$${\rm dim} {\rm Hom}_{{\rm GL}_4(F)}(
Z(\Delta_2)_{N_2(F), \psi_2}, \tau)\leq 1,\
\tau\in {\rm Irr}({\rm GL}_4(F)).$$
One may easily formulate such questions for 
Arthur type representations of classical groups. 
These results are being written up as part of the thesis work of
graduate students of the first author at IIT Kanpur.
Their methods are considerably different from those
presented in this article.

{\bf Acknowledgements.}
We want to thank Dipendra Prasad for many stimulating
discussions on the topics of this article and
for sharing many of his insights on this subject. The
possibility of the
multiplicity one property for ${\rm GL}_4(F)$
stated above was also suggested to us
by D.~Prasad.

\noindent{\bf AI declaration.}
The first author came across
the property of cubic division algebras mentioned in Lemma
\ref{lemma: special_conjugations}
on ChatGPT 5.6 Sol while he was trying to compute the rank of
the integral
\eqref{intro_tjm_int} for representations of $D^\times$ with
Swan conductor $1$. The authors verified it and gave a proof of it. We also used ChatGPT Astra 6 for proofreading the
article and searching the literature on Archimedean analysis in
the global case in Section \ref{global_case}.

\subsection{Notation}\label{notations}
Let $F$ be a non-Archimedean local field of residue characteristic $p$. Let
$\mathfrak{o}_F$ be the ring of integers of $F$, and let $\mathfrak{p}_F$ be
the maximal ideal of $\mathfrak{o}_F$. The residue field
$\mathfrak{o}_F/\mathfrak{p}_F$ is denoted by $k_F$ and the cardinality of
$k_F$ is denoted by $q_F$. We fix a generator $\varpi_F$ of $\mathfrak{p}_F$.
Let $D$ be a central division algebra of degree $3$ over $F$. Let
$\mathfrak{o}_D$ be the maximal order of $D$. Its maximal ideal will be
denoted by $\mathfrak{p}_D$. We fix a generator $\varpi_D$ of
$\mathfrak{p}_D$. Let ${\rm Tr}_{D/F}$ and ${\rm Nr}_{D/F}$ be the reduced
trace and reduced norm of $D$, respectively. Let $\psi_0$ be an additive
character of $F$ that is non-trivial on $\mathfrak{o}_F$ and trivial on
$\mathfrak{p}_F$. Let $\psi_D:D\rightarrow \mathbb{C}^\times$ be the character
$\psi_0\circ{\rm Tr}_{D/F}$. We also write $\psi(x)$ for $\psi_D(x)$ when
$x\in D$. Denote by $\nu_F$ the restriction to $F^\times$ of the absolute
value $|\cdot|_F$ on $F$ such that $\nu_F(\varpi_F)=|\varpi_F|_F=q_F^{-1}$.
Similarly, we define the character $\nu_D$ of $D^\times$ by
$\nu_D(x)=|x|_D=|{\rm Nr}_{D/F}(x)|_F$. The $\varpi_D$-adic valuation on $D$
is denoted by $\operatorname{val}$.

Let $G$ be the group ${\rm GL}_6(F)$, and let $P$ be the parabolic subgroup
consisting of block upper triangular matrices of type $(3,3)$. Let $M$ be its
Levi subgroup consisting of block diagonal matrices of type $(3,3)$. We denote
by $N$ the unipotent radical of $P$. Let $G_D$ be the group ${\rm GL}_2(D)$,
let $P_D$ be the upper triangular minimal parabolic subgroup of $G_D$, and let
$M_D$ be the diagonal Levi subgroup of $P_D$. We denote by $N_D$ the unipotent
radical of $P_D$. We identify $N_D$ and $N$ with $D$ and $M_{3\times 3}(F)$,
respectively, by taking the upper right block. Using these identifications, we
consider $\psi_D$ as a character of $N_D$ and denote by $\psi$ the character
$X\mapsto \psi_0({\rm Tr}(X))$ of $N$. We denote the determinant character on
${\rm GL}_n$ by ${\rm det}_n$. We also denote by $\nu_F$ the character
$\nu_F\circ{\rm det}_n$ of ${\rm GL}_n(F)$. When there is no confusion, we use
the same notation for an algebraic group and its group of $F$-rational points.

\section{The split case}\label{split_case}
\subsection{}\label{definitions_bz}
Speh representations attached to cuspidal representations are irreducible when
restricted to the $(n-1, 1)$ parabolic subgroup of ${\rm GL}_n(F)$, and this
restriction can be described inductively using the Bernstein--Zelevinsky
derivatives. So, we begin this section with a review of the
Bernstein--Zelevinsky theory of derivatives, which will also help us to fix
the notation for the later results. We follow \cite[Section 5.1]{BZ0} and
\cite[Section 3]{BZ1}. Let $P_r$ be the mirabolic subgroup of ${\rm GL}_r(F)$,
and let $V_r$ be the unipotent radical of $P_r$. For $r\geq 2$, we have
$$P_r=\left\{\begin{pmatrix}A&X\\0&1\end{pmatrix}
  :A\in {\rm GL}_{r-1}(F), X\in {\rm M}_{r-1\times 1}(F) \right\}$$
and
$$V_r=
\left\{\begin{pmatrix}I_{r-1}
&X\\0&1\end{pmatrix}:X\in {\rm M}_{r-1\times 1}(F)
\right\}.$$
Let $\psi_r:V_r\rightarrow \mathbb{C}^\times$ be the character
$\psi_r(v)=\psi_0(v_{r-1,r})$ for $r\geq2$. We set $P_1=V_1={\rm
GL}_0(F)=\{1\}$. For a locally compact totally disconnected group $H$, let
${\rm Rep}(H)$ be the category of smooth complex representations of $H$. We
have four functors
$$\Phi^+:{\rm Rep}(P_{r-1})\rightarrow {\rm Rep}(P_r),\ \Phi^-
:{\rm Rep}(P_r)\rightarrow {\rm Rep}(P_{r-1}),$$
and
$$\Psi^+:{\rm Rep}({\rm GL}_{r-1}(F))\rightarrow
{\rm Rep}(P_r), \Psi^-:{\rm Rep}(P_r)\rightarrow {\rm Rep}({\rm
GL}_{r-1}(F))$$ given by $\Phi^-(W)=\nu_F^{-1/2}W_{V_r, \psi_r}$,
$\Phi^+(W)={\rm ind}_{P_{r-1}V_r}^{P_r}(\nu_F^{1/2}W\otimes \psi_r)$, where
$\ind$ denotes unnormalised compact induction. Also, $\Psi^+(W)$ is the
inflation of $\nu_F^{1/2}W$ to $P_r$ and $\Psi^-(W)=\nu_F^{-1/2}W_{V_r, 1}$.
Here $W_{V_r,\psi_r}$ denotes the space of $(V_r,\psi_r)$-coinvariants. For
$r=1$, $\Psi^+$ and $\Psi^-$ are the identity functors. The fundamental exact
sequence
$$0\rightarrow \Phi^+\Phi^-(W)\rightarrow
W\rightarrow \Psi^+\Psi^-(W)\rightarrow 0$$ gives a filtration on a smooth
representation $(\tau, W)$ of $P_r$ defined by setting
$\tau_k=(\Phi^+)^{k-1}(\Phi^-)^{k-1}(\tau)$ for $1\leq k\leq r$ and
$\tau_{r+1}=0$. We then have
$\tau_k/\tau_{k+1}\simeq(\Phi^+)^{k-1}\Psi^+(\tau^{(k)})$, where $\tau^{(k)}$
is a representation of ${\rm GL}_{r-k}(F)$ given by
$\tau^{(k)}=\Psi^{-}(\Phi^-)^{k-1}(\tau)$. The representation $\tau^{(k)}$ is
called the $k$-th derivative of $\tau$. For a representation of ${\rm
GL}_r(F)$, we take the derivatives of its restriction to $P_r$. All these
constructions make sense for the group ${\rm GL}_{r}(\mathbb{F}_q)$. We will
use the same notation for the finite field versions, taking $\psi_0$ to be a
non-trivial additive character of $\mathbb F_q$ and $\nu_F$ to be the trivial
character.

Let $\delta$ be an irreducible cuspidal representation of ${\rm GL}_r(F)$, and
let $u(\delta, 2)$ be the unique irreducible subrepresentation of the
normalised parabolic induction $\delta|\cdot|_F^{-1/2}\times
\delta|\cdot|_F^{1/2}$. The Speh representation $u(\delta, 2)$ has a unique
non-trivial derivative of positive order, namely the one of order $r$, i.e.,
$u(\delta, 2)^{(k)}=0$ for $k>0$, $k\neq r$, and
$$u(\delta, 2)^{(r)}\simeq|\cdot|_{F}^{-1/2}\delta.$$
The above isomorphism gives us
\begin{equation}\label{speh_rest}
  {\rm Res}_{P_{2r}}u(\delta, 2)\simeq
  (\Phi^+)^{r-1}\Psi^+(|\cdot|_{F}^{-1/2}\delta).
\end{equation}
Since $(\Phi^+)^{k-1}\Psi^+(\sigma)$ is an irreducible representation of $P_n$
for any irreducible smooth representation $\sigma$ of ${\rm GL}_{n-k}(F)$, we
get that the $P_{2r}$-representation in \eqref{speh_rest} is irreducible. When
$\tau$ is an irreducible cuspidal representation of ${\rm
GL}_r(\mathbb{F}_q)$, we denote by ${\rm Sp}(\tau)$ the non-generic
constituent of the parabolic induction $\tau\times \tau$. As in the $p$-adic
case, the representation ${\rm Sp}(\tau)$ is irreducible when restricted to
$P_{2r}$ and we have
$${\rm Res}_{P_{2r}}{\rm Sp}(\tau)\simeq(\Phi^+)^{r-1}\Psi^+(\tau)$$
(see \cite[Theorem~3.5]{BZ2} for the $p$-adic case and \cite[Corollary
13.8]{zelevinsky_finite} for the finite field case).

\subsection{}
For a smooth representation $(\pi, V)$ of ${\rm GL}_6(F)$, the twisted Jacquet
module $V_{N, \psi}$ is a smooth representation of $M_\psi$, the stabiliser in
$M$ of the character $\psi$. Note that
$$M_\psi=\left\{\begin{pmatrix}A&0\\0&A\end{pmatrix}:A\in {\rm GL}_3(F)\right\}.$$
With this identification, we consider $V_{N, \psi}$ as a representation of
${\rm GL}_3(F)$. Since the unipotent radical $N$ of the $(3,3)$ parabolic $P$
and the diagonal copy of $P_3$ are contained in $P_6$, we will use the induced
model for the mirabolic restriction of the Speh representation $u(\delta, 2)$
to compute the action of $P_3$ on the ${\rm GL}_3(F)$-representation
$u(\delta, 2)_{N, \psi}$.
\begin{proposition}\label{speh_mirabolic_irr}
Let $\delta$ be an irreducible cuspidal representation of ${\rm GL}_3(F)$. The
restriction of the ${\rm GL}_3(F)$-representation $u(\delta, 2)_{N, \psi}$ to
$P_3(F)$ is the Gelfand--Graev representation $(\Phi^+)^2\Psi^+(1)$. Here $1$
denotes the trivial representation of ${\rm GL}_0(F)$. Thus, $u(\delta,
2)_{N(F), \psi}$ is an irreducible cuspidal representation of ${\rm GL}_3(F)$.
The same assertion holds over $\mathbb F_q$ with ${\rm Sp}(\delta)$ in place
of $u(\delta,2)$.
\end{proposition}

\begin{proof}
  Let $R$ be the $(2,1)$ parabolic subgroup of ${\rm GL}_3(F)$. Let
  $H$ be the group $(R\times P_3)\ltimes N$. As block matrices, we
  have
$$H=\begin{pmatrix}R&M_{3\times 3}(F)\\0&P_3\end{pmatrix}.$$
We can identify $P_6/(P_5V_6)$ with $F^5\setminus\{0\}$ by sending $g$ to the
last row of $\bar g^{-1}$, where $\bar g$ is the upper left $5\times 5$ block
of $g$. The $H$-orbits on $P_6/(P_5V_6)$ are given by
 \begin{equation}
       \mathcal{O}_1=H(0,0,0,0,1),\
        \mathcal{O}_2=H(0,0, 1, 0,0),\ \mathcal{O}_3=H(1,0,0,0,0).
\end{equation}
Note that ${\rm res}_{P_6}u(\delta, 2)$ is given by
$(\Phi^+)^2\Psi^+(\nu_F^{-1/2}\delta)$. Taking into account the normalising
factors, we let $\kappa$ be the inflation of $\nu_F\delta$ to $P_4$ and set
$\tau=\ind_{P_4V_5}^{P_5}(\kappa\otimes\psi_5)$. The Mackey components of the
restriction ${\rm res}_{H(F)}u(\delta, 2)$ are given by
$$\gamma_i=\ind_{H(F)\cap (P_5)^{w_i}V_6}^{H(F)}(\tau^{w_i}\otimes \psi_6^{w_i}),
\ i\in \{1,2,3\},$$ where the $w_i$ are the permutation matrices $w_1=\id$,
$w_2=(3,5)$ and $w_3=(1,5)$. Here we use the convention
$\sigma^w(h)=\sigma(w^{-1}hw)$. Let $U=N\cap V_6$. On the fibre at
$(a_1,\dots,a_5)$, the character of $U$ agrees with $\psi|_U$ if and only if
$(a_1,a_2,a_3)=(0,0,1)$. Thus, $(\gamma_1)_{N(F),\psi}$ and
$(\gamma_3)_{N(F),\psi}$ are both zero.

To understand the inducing subgroup of $\gamma_2$, we set
$$
A=\begin{pmatrix}
  x_{11}&x_{12}\\
  x_{21}&x_{22}
\end{pmatrix}, \quad B=\begin{pmatrix}
  x_{14}&x_{15}\\
  x_{24}&x_{25}
\end{pmatrix},
\quad
C=\begin{pmatrix}
x_{44}&x_{45}\\
x_{54}&x_{55}
\end{pmatrix},
\quad
b=\binom{x_{13}}{x_{23}}
$$
and
$$
u=\binom{x_{16}}{x_{26}},
\ 
c=\binom{x_{46}}{x_{56}},
\ 
J=\begin{pmatrix}0&1\\1&0\end{pmatrix}.
$$
The group $H_1(F)=H(F)\cap P_5^{w_2}V_6$ is the set of matrices of
the form
$$
\left\{
h=\begin{pmatrix}
A&b&B&u\\
0&1&0&t\\
0&0&C&c\\
0&0&0&1
\end{pmatrix}
:
\begin{gathered}
A,C\in\mathrm{GL}_2(F),\quad B\in M_2(F),\\
b,u,c\in F^{2\times1},\quad t\in F
\end{gathered}
\right\}.
$$
The representation $\rho=\tau^{w_2}\otimes \psi_6^{w_2}$ on $H_1(F)$
is given by setting
$$
\rho(h)
=
\psi_0(t)\,
\tau\!\begin{pmatrix}
A&BJ&b\\
0&JCJ&0\\
0&0&1
\end{pmatrix}.
$$
Thus, $\gamma_2=\ind_{H_1(F)}^{H(F)}\rho$. Let us define $H_2=(\Delta
P_3)\ltimes N$, where $\Delta P_3$ is the diagonal image of $P_3$ in $M\simeq
{\rm GL}_3(F)^2$. Note that the rows $(0,0,1,a_4,a_5)$ form a single
$N$-orbit. Taking $(U,\psi|_U)$-coinvariants amounts to restricting the
functions to this orbit. Thus, as an $H_2(F)$-representation,
$(\gamma_2)_{U,\psi|_U}$ is isomorphic to
$$\ind_{H_2(F)\cap H_1(F)}^{H_2(F)}\rho.$$ Let $N_1=N\cap H_1$. This implies
that, as a vector space, $(\gamma_{2})_{N(F),\psi}$ is isomorphic to
$\rho_{N_1(F), \psi}$, and $\rho_{N_1(F), \psi}$ is isomorphic to
$\tau_{N_2(F), \eta_2}$, where $N_2$ and its character $\eta_2$ are given by
$$N_2(F)=\left\{n(B)=\begin{pmatrix}I_2&B&0\\0&I_2&0\\0&0&1\end{pmatrix}
  \mid B\in M_{2\times 2}(F)\right\},\quad \eta_2(n(B))=\psi_0({\rm Tr}(BJ)).$$
The action of an element
$$\Delta\left(\begin{pmatrix}A&b\\0&1\end{pmatrix}\right),
A\in {\rm GL}_2(F), b\in {\rm M}_{2\times 1}(F)$$
in the group $\Delta P_3$ on $\tau_{N_2(F), \eta_2}$
is induced by the operator
$$\nu_F(A)^{-1}\tau\begin{pmatrix}A&0&b\\0&JAJ&0\\0&0&1\end{pmatrix}.$$
Indeed, in taking the $(N,\psi)$-coinvariants, we integrate against
$\psi^{-1}$ over $N_1(F)\backslash N(F)$. The factor $\nu_F(A)^{-1}$
comes from the change of variables $z\mapsto zA^{-1}$ on this
quotient, identified with $F^{1\times 2}$.

Let us define $K_1$ to be the group
$$\left\{\begin{pmatrix}A&B&b\\0&C&0\\0&0&1\end{pmatrix}: A, C\in {\rm
GL}_2(F),\ B\in M_2(F),\ b\in F^{2\times1}
\right\}.$$
Note that $K_1\backslash P_5/(P_4V_5)$ can be identified with
the $K_1$-orbits on $F^4\setminus \{0\}$. These orbits are
$$\mathcal{O}_1^\prime=K_1(F)(0,0,0,1),\ \mathcal{O}_2^\prime=K_1(F)(1,0,0,0),$$
where $\mathcal{O}_2^\prime$ is the open orbit.
There are two coset representatives $w_1^\prime=\id$ and $w_2^\prime=(1,4)$.
Let $\gamma_1^\prime$ and $\gamma_2^\prime$ be the Mackey components of the
restriction of $\tau$ to $K_1(F)$,
$$\ind_{P_4V_5\cap K_1(F)}^{K_1(F)}(\kappa\otimes\psi_5)$$
and
$$\ind_{P_4^{w_2^\prime}V_5\cap K_1(F)}^{K_1(F)}(\kappa\otimes\psi_5)^{w_2^\prime}.$$
The $(N_2(F), \eta_2)$-coinvariants of $\gamma_1^\prime$
are zero. Indeed, at $(0,0,0,1)$, the subgroup of $N_2(F)$ for which the first
column of $B$ is zero acts trivially, whereas $\eta_2$ is non-trivial on it.
The same argument applies at any point of the closed orbit, since $J$ is
invertible. Note that $K_2(F)=P_4^{w_2^\prime}(F)V_5(F)\cap K_1(F)$ consists
of matrices of the form
$$
h=
\begin{pmatrix}
1&0&0&0&x_{15}\\
x_{21}&x_{22}&x_{23}&x_{24}&x_{25}\\
0&0&x_{33}&x_{34}&0\\
0&0&x_{43}&x_{44}&0\\
0&0&0&0&1
\end{pmatrix},
$$
where $x_{22}\neq0$ and $(x_{ij})_{3\leq i,j\leq4}\in{\rm GL}_2(F)$.
Conjugation of $h$ by $w_2^\prime$ gives
$$
h^{w_2^\prime}=
\begin{pmatrix}
x_{44}&0&x_{43}&0&0\\
x_{24}&x_{22}&x_{23}&x_{21}&x_{25}\\
x_{34}&0&x_{33}&0&0\\
0&0&0&1&x_{15}\\
0&0&0&0&1
\end{pmatrix}.
$$
From the above
description of $h^{w_2^\prime}$, we have
$$(\kappa\otimes\psi_5)^{w_2^\prime}(h)=
\psi_0(x_{15})\,
(\nu_F\delta)\!\begin{pmatrix}
x_{44}&0&x_{43}\\
x_{24}&x_{22}&x_{23}\\
x_{34}&0&x_{33}
\end{pmatrix}.
$$

Note that the stabiliser of $(N_2(F),\eta_2)$ in $K_1(F)$ is $K_3(F)N_2(F)$, where
$$K_3(F)=
\left\{
\begin{pmatrix}A&0&b\\
0&JAJ&0\\
0&0&1
\end{pmatrix}
\,\mid\, A\in{\rm GL}_2(F),\ b\in F^{2\times 1}\right\}.$$
From the observation that $(K_3(F)N_2(F))K_2(F)=K_1(F)$,
we get that
$${\rm res}_{K_3(F)N_2(F)}\gamma_2^\prime\simeq
\ind_{K_3(F)N_2(F)\cap K_2(F)}^{K_3(F)N_2(F)}(\kappa\otimes\psi_5)^{w_2^\prime}.$$
If we set $K_4(F)=K_3(F)N_2(F)\cap K_2(F)$, we have
$$
K_4(F)
=
\left\{
\begin{pmatrix}
1&0&0&0&x_{15}\\
x_{21}&x_{22}&x_{23}&x_{24}&x_{25}\\
0&0&x_{22}&x_{21}&0\\
0&0&0&1&0\\
0&0&0&0&1
\end{pmatrix}
:
\begin{gathered}
x_{22}\in F^\times,\\
x_{15},x_{21},x_{23},x_{24},x_{25}\in F
\end{gathered}
\right\}
$$
and
$$
(\kappa\otimes\psi_5)^{w_2^\prime}(h)
=
(\kappa\otimes\psi_5)(h^{w_2^\prime})
=
\psi_0(x_{15})\,\nu_F(x_{22})^2\,
\delta\!\begin{pmatrix}
1&0&0\\
x_{24}&x_{22}&x_{23}\\
x_{21}&0&x_{22}
\end{pmatrix},\ h\in K_4(F).
$$
The group $K_2(F)\cap N_2(F)$ acts through the subgroup $N_3(F)$ of
${\rm GL}_3(F)$ given by
$$N_3(F)=\left\{h=\begin{pmatrix}1&0&0\\ x_{24}&1&x_{23}\\0&0&1\end{pmatrix}:
 x_{24},x_{23}\in F\right\},\  \eta_3(h)=\psi_0(x_{23}).$$
Here $\eta_3$ corresponds to the restriction of $\eta_2$.
As before, integration over $(K_2(F)\cap N_2(F))\backslash N_2(F)$,
which we identify with the first row of $B$, gives a factor
$\nu_F(x_{22})^{-1}$. Together with the factor $\nu_F(A)^{-1}$
obtained above, this cancels $\nu_F(x_{22})^2$.
Thus, we get that
\begin{equation}\label{last_step_lemma_1}
{\rm res}_{P_3}u(\delta,2)_{N,\psi}\simeq
\ind_{K_2(F)\cap K_3(F)}^{K_3(F)}\lambda,
\end{equation}
where $\lambda$ is the representation of $K_2(F)\cap K_3(F)$
on $\delta_{N_3(F),\eta_3}$ induced by
$$h\longmapsto\psi_0(x_{15})\,
\delta\!\begin{pmatrix}1&0&0\\0&x_{22}&0\\x_{21}&0&x_{22}\end{pmatrix}.$$
Note that $K_3(F)$ can be identified with the mirabolic subgroup $P_3$ of
${\rm GL}_3(F)$ by sending the element corresponding to $(A,b)$ to
$\left(\begin{smallmatrix}A&b\\0&1\end{smallmatrix}\right)$.
On conjugating by ${\rm diag}(J,1)$,
$K_2(F)\cap K_3(F)$ can be identified with $P_2(F)V_3(F)$, and the
character $\psi_0(x_{15})$ becomes $\psi_3$ on $V_3(F)$.
Since $\delta$ is a cuspidal representation of ${\rm GL}_3(F)$,
the restriction of $\lambda$ to $P_2(F)$ is isomorphic to
$\Phi^+\Psi^+(1)$. Indeed, we may use the transpose-inverse
automorphism, interchange the second and third coordinates and conjugate by
$\mathrm{diag}(1,-1,1)$ to
carry $(N_3(F),\eta_3)$ onto $(V_3(F),\psi_3)$. The resulting twists by characters
of the determinant do not change $\Phi^+\Psi^+(1)$, since these
characters are trivial on $V_2(F)$.
Thus, the right hand side of \eqref{last_step_lemma_1} is
isomorphic to $(\Phi^+)^2\Psi^+(1)$.
This shows that the ${\rm GL}_3(F)$-representation
$u(\delta,2)_{N,\psi}$ is irreducible and cuspidal, since its
restriction to $P_3$ is irreducible and its first two derivatives
are zero (see \cite[Section~4.4]{BZ1}).
\end{proof}

We note that the above proposition fails for the Speh representation
$u(\delta, 2)$, where $\delta$ is a cuspidal representation of ${\rm
GL}_4(F)$. In this case, let $N_{4,4}$ be the unipotent radical of the $(4,4)$
parabolic subgroup of ${\rm GL}_8(F)$, and let $\psi$ be the corresponding
trace character. Then the representation $u(\delta, 2)_{N_{4,4}(F), \psi}$ of
${\rm GL}_4(F)$ is not of finite length. It can be checked, using the same
arguments as in the proof of the above proposition, that the highest
derivative of the ${\rm GL}_4(F)$-representation $u(\delta, 2)_{N_{4,4}(F),
\psi}$ is not finite dimensional.

\begin{remark}\normalfont
We will prove in Section~\ref{section_character_comparisions}, under
the hypotheses of the corollary in that section, that the representation
$u(\delta,2)_{N(F),\psi}$ is isomorphic to
$(\omega_\delta\circ{\rm det}_3)\otimes\delta^\vee$.
Here $\omega_\delta$ is the central character of $\delta$.
We have the maps
$$\delta\otimes\delta\lhook\joinrel\longrightarrow
(\nu_F^{1/2}\delta\times\nu_F^{-1/2}\delta)_{N(F),\psi}
\twoheadrightarrow u(\delta,2)_{N(F),\psi}.$$
The first map is given by the open orbit
(see \cite[Theorem~4.13]{venkat_tjm}). To conclude that
$(\omega_\delta\circ{\rm det}_3)\otimes\delta^\vee$ occurs as a
quotient of $\delta\otimes\delta$, it is enough to show that the
composite is non-zero. This leads us to the natural question
whether this representation occurs as a quotient of
${\rm Sym}^2\delta$ or of $\wedge^2\delta$. For work on a similar
problem for trilinear forms on ${\rm GL}_2(F)$, we refer to
D. Prasad's article \cite[Theorem~3]{dp_seasaw}.
\end{remark}

\subsection{}
We prove the following lemma using the bialgebra structure on
$\mathcal{R}=\bigoplus_{n\geq 0}\mathcal{R}_n$, where $\mathcal{R}_n$
is the Grothendieck group of smooth representations of ${\rm GL}_n(F)$ of
finite length. We recall some of these
constructions here, and we refer to \cite[Section 1.7]{BZ2}.  Let
$\pi_i$ be an irreducible representation of ${\rm GL}_{n_i}(F)$, for
$i\in \{1,2\}$.  The product of the classes $[\pi_1]$ and $[\pi_2]$ in
$\mathcal{R}_{n_1}$ and $\mathcal{R}_{n_2}$ is given by the parabolic
induction
$$[\pi_1]\cdot[\pi_2]=[\pi_1\times \pi_2],$$
and the coproduct
$\Delta:\mathcal{R}\rightarrow \mathcal{R}\otimes\mathcal{R}$ is
defined by setting, for any irreducible smooth representation $\pi$ of
${\rm GL}_n(F)$,
$$\Delta([\pi])=\sum_{i=0}^n[\pi_{N_{i, n-i}(F)}],$$
where $N_{i, n-i}$ is the unipotent radical of  the standard
parabolic subgroup consisting of block matrices of type $(i, n-i)$. Here
$\pi_{N_{i,n-i}(F)}$ denotes the normalised Jacquet module, and we identify
$\mathcal R_0$ with $\mathbb Z$.
This structure $(\mathcal{R}, \cdot, \Delta)$ makes $\mathcal{R}$ into
a bialgebra. Let $\chi$ be a smooth character of $F^\times$ and let ${\rm
St}_2$ be the Steinberg representation of ${\rm GL}_2(F)$. We have
\begin{equation}
    \Delta([\chi\circ {\rm det}_2])=
    [\chi\circ {\rm det}_2]\otimes 1+[\chi\nu_F^{-1/2}]\otimes[\chi\nu_F^{1/2}]+1\otimes
    [\chi\circ {\rm det}_2]
    \end{equation}
and
\begin{equation}
    \Delta([\chi\circ {\rm det}_2\otimes {\rm St}_2])=
    [\chi\circ {\rm det}_2\otimes {\rm St}_2]\otimes 1+
    [\chi\nu_F^{1/2}]\otimes[\chi\nu_F^{-1/2}]+1\otimes
    [\chi\circ {\rm det}_2\otimes {\rm St}_2].
    \end{equation}
\begin{lemma}\label{principal_jacquet}
Let $\chi_1$, $\chi_2$ and $\chi_3$ be three smooth
characters of $F^\times$. Let $\Pi$ be the
induced representation
$$\Pi=(\chi_1\circ {\rm det}_2)\times
(\chi_2\circ {\rm det}_2)\times (\chi_3\circ {\rm det}_2).$$ In the
Grothendieck group of ${\rm GL}_3(F)\times{\rm GL}_3(F)$, the class of the
normalised Jacquet module $\Pi_N$ is the sum of the classes of the following
representations.
\begin{enumerate}
    \item $(\chi_1\times\chi_2\times \chi_3)\nu_F^{-1/2}\boxtimes
    (\chi_1\times\chi_2\times\chi_3)\nu_F^{1/2}$,
    \item $A_{ij}^-\boxtimes A_{kj}^+$,
    for each permutation $(i, j, k)$ of $(1,2,3)$, where
    $A_{ij}^{\pm}$ is the representation
    $(\chi_i\circ {\rm det}_{2})\times (\chi_j\nu_F^{\pm 1/2})$.
\end{enumerate}
We set
$$\Pi'=((\chi_1\circ {\rm det}_2){\rm St}_2)\times ((\chi_2\circ {\rm
  det}_2){\rm St}_2)\times ((\chi_3\circ {\rm det}_2){\rm St}_2).$$
Similarly, the class of the normalised Jacquet module $\Pi'_N$ is the sum of
the classes of the following representations.
\begin{enumerate}
    \item $(\chi_1\times\chi_2\times \chi_3)\nu_F^{1/2}\boxtimes
    (\chi_1\times\chi_2\times\chi_3)\nu_F^{-1/2}$,
    \item $B_{ij}^{+}\boxtimes B_{kj}^{-}$,
    for each permutation $(i, j, k)$ of $(1,2,3)$, where
    $B_{ij}^{\pm}$ is the representation
    $((\chi_i\circ {\rm det}_2){\rm St}_2)\times (\chi_j\nu_F^{\pm 1/2})$.
\end{enumerate}
\end{lemma}
\begin{proof}
    The proof is a consequence of the fact that
    $\Delta(xy)=\Delta(x)\Delta(y)$, for all $x, y\in \mathcal{R}$. We take
the terms of bidegree $(3,3)$ in the product of the three coproducts in each
case.
\end{proof}

\begin{lemma}
\label{principal_tjm}With the notation of the above lemma, the twisted
  Jacquet module $\Pi_{N, \psi}$ as a representation of
  ${\rm GL}_3(F)$ is isomorphic to the induced representation
  $$(\chi_1\chi_2)\times(\chi_1\chi_3)\times(\chi_2\chi_3).$$
\end{lemma}
\begin{proof}
The proof follows from
\cite{venkat_tjm}.
We set $D_i=\chi_i\circ\det_2$. On applying
\cite[Theorem~4.13 and Proposition~5.1(3)]{venkat_tjm}
with $(n,r)=(3,2)$, $\rho_1=D_1$, and
$\rho_2=D_2\times D_3$, we get that only the $k=0$ term $V_0$
survives. Indeed, the $k=1$ term vanishes as it
contains the Whittaker
quotient $(D_1)_{V_2,\psi_2}=0$. Since the highest derivative of
$D_2\times D_3$ is $(D_2\times D_3)^{(2)}=(\chi_2\times\chi_3)\nu_F^{-1/2}$,
we have $\Phi^-(D_2\times D_3)\simeq\Psi^+((\chi_2\times\chi_3)\nu_F^{-1/2})$.
Thus by \cite[(5.1)]{venkat_tjm}, the inducing character of $V_0$
at ${\rm diag}(a,b,c)$ is $\chi_1(ab)\chi_2(ac)\chi_3(bc)$, which proves
the lemma.
\end{proof}

\section{The finite field case}\label{section:finite_fields_case}
The cuspidality of the twisted Jacquet module
${\rm Sp}(\delta)_{N,\psi}$ as a representation of
${\rm GL}_3(\mathbb{F}_q)$, together with the work of D.~Prasad
\cite[Section 7]{dp_imrn_degenerate} on degenerate Whittaker models,
completely determines ${\rm Sp}(\delta)_{N,\psi}$ as a
${\rm GL}_3(\mathbb{F}_q)$-representation. We prove the following theorem.
\begin{theorem}
  Let $\delta$ be an irreducible cuspidal representation of
  ${\rm GL}_3(\mathbb{F}_q)$. Let ${\rm Sp}(\delta)$ be the
  non-generic constituent of the parabolically induced representation
  $\delta\times\delta$ of ${\rm GL}_6(\mathbb{F}_q)$. Then
  ${\rm Sp}(\delta)_{N,\psi}$ is isomorphic to
  $(\omega_\delta\circ{\rm det})\otimes\delta^\vee$.
\end{theorem}
\begin{proof}
  Assume that $\delta=R_{T,\theta}$, where
  $T\simeq\mathbb{F}_{q^3}^\times$ is an elliptic maximal torus of
  ${\rm GL}_3(\mathbb{F}_q)$ and $\theta$ is a regular character of $T$.
  From Proposition~\ref{speh_mirabolic_irr}, we know that
  ${\rm Sp}(\delta)_{N,\psi}$ is an irreducible cuspidal
  representation of ${\rm GL}_3(\mathbb{F}_q)$. From D.~Prasad's work
  on degenerate Whittaker models, we get that, in the Grothendieck group,
    $${\rm St}(\delta)_{N,\psi}-
    {\rm Sp}(\delta)_{N,\psi}={\rm ind}_{\mathbb{F}_{q^3}^\times}
    ^{{\rm GL}_3(\mathbb{F}_q)}\theta^2.$$
  Here ${\rm St}(\delta)$ is the generic constituent of
  $\delta\times\delta$. On applying the result of Harshitha and
  Venketasubramanian \cite[Theorem~4.18]{venkat_tjm} with $n=r=3$ and
  $\rho_1=\rho_2=\delta$, we get
    $${\rm St}(\delta)_{N,\psi}+{\rm Sp}(\delta)_{N,\psi}
    =\bigl(\delta\otimes\delta\bigr)
    \oplus
    {\rm ind}_{\mathbb{F}_q^\times
    U_3}^{{\rm GL}_3(\mathbb{F}_q)}(\omega_\delta^2\psi_U),$$
  where $U_3$ is the upper triangular unipotent subgroup of
  ${\rm GL}_3(\mathbb{F}_q)$ and $\psi_U(u)=\psi_0(u_{12}+u_{23})$.
  The term corresponding to $k=0$ is $\delta\otimes\delta$. For $k=1$,
  we get the second summand by restricting $\delta$ to the mirabolic
  subgroup.

Observe that for a regular elliptic element
$t\in\mathbb{F}_{q^3}^\times \setminus\mathbb{F}_q^\times$,
the character of the second summand at $t$ is zero.
Thus, the above two equalities give
\begin{equation}\label{finite_field_special_id}
\chi_{{\rm Sp}(\delta)_{N,\psi}}(t)
=\frac{1}{2}\left[\left(\sum_{i=0}^{2}\theta^{q^i}(t)\right)^2
-\sum_{i=0}^{2}\theta^{2q^i}(t)\right]
=(\omega_\delta\circ{\rm det})(t)\chi_{\delta^\vee}(t).
\end{equation}
Here we have used the fact that $\det(t)=t^{1+q+q^2}$ and
$\omega_\delta=\theta|_{\mathbb F_q^\times}$. Both representations
are cuspidal and have central character $\omega_\delta^2$. Since
$3$ is prime, the semisimple part of an element at which either
character is non-zero is either scalar or regular elliptic.
In the former case the characters agree by Green's formula
\cite[Theorem~2]{dp_imrn_degenerate}, and in the latter case by the
above computation. This proves the theorem.
\end{proof}

\section{Review of intertwining operators}\label{section_intertwining_operators}
In this section, we review some results on the standard intertwining
operator for the group $\mathrm{GL}_2(D)$. For the proofs, the reader
may refer to \cite{ol74}. Our aim in this section is to obtain a precise
formula for the map induced by the standard intertwining operator on the
twisted Jacquet modules and to use it to compute the twisted Jacquet
modules of Speh representations.

\subsection{}
In this section, we allow $D$ to be a central division algebra of
degree $d$ over $F$ and put $q=q_F$. Let $G$ be the algebraic group
of units of $A=M_2(D)$, i.e., $G(R)=(A\otimes_F R)^\times$ for
any commutative $F$-algebra $R$. Then $G(F)=G_D={\rm GL}_2(D)$.
Let $K$ denote the maximal compact subgroup
${\rm GL}_2(\mathfrak{o}_D)$ of $G_D$. Let $P$ be the minimal
parabolic subgroup of $G$ consisting of upper triangular matrices,
let $P^{-}$ be the opposite parabolic subgroup, and let $N$ be
the unipotent radical of $P$. Their $F$-points are denoted by
$P_D$, $P_D^{-}$ and $N_D$, respectively.
As in Section~\ref{notations}, we write $\psi_D(n(x))=\psi(x)
=\psi_0(\Trd(x))$, where $n(x)=
\left(\begin{smallmatrix}1&x\\0&1\end{smallmatrix}\right)$.
We fix the Haar measure $dx$ on $D$ so that the volume of
$\mathfrak{o}_D$ is $1$, and use the identification $N_D\simeq D$
to fix the Haar measure $dn$ on $N_D$. We take $dk$ to be the Haar
measure on $K$ of total mass $1$.

Let $(\tau,V_\tau)$ be an irreducible unitary smooth representation of
$D^\times$ and let
$I(\tau,s)=\tau\nu_D^{s/2}\times\tau\nu_D^{-s/2}$ denote
the normalised principal series representation of $G_D$, where
$s\in\mathbb{C}$. The representation space for $I(\tau,s)$ consists
of locally constant $V_\tau\otimes V_\tau$-valued functions $f$ on
$G_D$ satisfying
\[
 f(pg)=\Delta(p)^{\frac{s+d}{2}}(\tau\otimes\tau)(p)f(g)
\]
for all $p=\left(\begin{smallmatrix} x & * \\ & y\end{smallmatrix}\right)
\in P_D$ and $g\in G_D$, where $\Delta(p)=|xy^{-1}|_D$ and
$(\tau\otimes\tau)(p)=\tau(x)\otimes\tau(y)$. Note that the modulus
character of $P_D$ is $\Delta^d$. The Iwasawa decomposition
$G_D=P_DK$ gives an embedding
$I(\tau,s)\hookrightarrow C^\infty(K,V_\tau\otimes V_\tau)$ by
restriction $f\mapsto f|_K$ for all $s$. Note that since $\Delta$
is trivial on $P_D\cap K$, the images of
$I(\tau,s)$, for all $s\in\mathbb C$, as vector spaces inside
$C^\infty(K,V_\tau\otimes V_\tau)$ are the same and henceforth
will be identified. This allows one to define a $G_D$-invariant
sesquilinear pairing on $I(\tau,s)\times I(\tau,-\overline{s})$ by
\[
 (f_1,f_2):=\int_K(f_1(k),f_2(k))\,dk,
\]
where the inner product in the integrand is the one on $V_\tau\otimes V_\tau$
with respect to which $\tau\otimes\tau$ is a unitary representation.
We take the inner product to be linear in the first variable.

\subsection{}
\label{section: intertwining-operators}
Define the intertwining operator
$$M(s):I(\tau,s)\longrightarrow I(\tau,-s),\ \textup{Re}(s)>0$$
by
\[
 (M(s)f)(g):=\int_{N_D}T(f(wng))\,dn,
\]
where $T(u\otimes v)=v\otimes u$ is the flip operator on
$V_\tau\otimes V_\tau$ and
$w=\left(\begin{smallmatrix}0&1\\1&0\end{smallmatrix}\right)$.
The operator $M(s)$ is well-defined when $\textup{Re}(s)>0$. Indeed,
on replacing $f$ by a right translate, it suffices to check absolute
convergence at the identity. Let $g\in K$ and split the integral as
\[
 \int_D T(f(wn(x)g))\,dx
 =\int_{\operatorname{val}(x)>-m} T(f(wn(x)g))\,dx
 +\int_{\operatorname{val}(x)\leq-m} T(f(wn(x)g))\,dx.
\]
Here $m$ is chosen large enough so that $f$ is right invariant
under the principal congruence subgroup
$\Gamma(m)=1+M_2(\mathfrak{p}_D^m)$ of $K$. Then, for $x\in D^\times$,
using the identity
\begin{equation}
	\left(\begin{smallmatrix}
		0 & 1 \\ 1 & 0
	\end{smallmatrix}\right) \left(\begin{smallmatrix}
	1 & x \\ 0 & 1
	\end{smallmatrix}\right) = \left(\begin{smallmatrix}
	0 & 1 \\ 1 & x
	\end{smallmatrix}\right) = \left(\begin{smallmatrix}
	1 & x^{-1} \\ 0 & 1
	\end{smallmatrix}\right) \left(\begin{smallmatrix}
	-x^{-1} & \\ & x
	\end{smallmatrix}\right) \left(\begin{smallmatrix}
	1 & 0 \\ x^{-1} & 1
	\end{smallmatrix}\right) \label{eqn: matrix-manipulation}
\end{equation}
and the fact that
$\{x\in D:\operatorname{val}(x)\leq-m\}
=\bigsqcup_{j=m}^\infty\varpi_D^{-j}\mathfrak{o}_D^\times$,
the latter integral evaluates to
\[
 \sum_{j=m}^\infty q^{-js}\!
  \int_{\varpi_D^{-j}\mathfrak{o}_D^\times}
  T\bigl((\tau(-x^{-1})\otimes\tau(x))f(g)\bigr)
       \frac{dx}{|x|_D^d}.
\]
Indeed, $\left(\begin{smallmatrix}1&0\\x^{-1}&1\end{smallmatrix}\right)
\in\Gamma(m)$ for $\operatorname{val}(x)\leq-m$ and $\Gamma(m)$ is
normal in $K$. Since $\tau$ is unitary and $|x|_D^{-d}dx$ is a Haar
measure on $D^\times$, the integral of the norm on each shell, before
multiplication by $q^{-j\operatorname{Re}(s)}$, is bounded independently
of $j$. This proves absolute convergence.
Moreover, the integrals in the above sum are periodic in $j$ with
period $d$. This follows on replacing $x$ by $\varpi_F^{-1}x$, since
the two central characters cancel. Summing the geometric series for
each residue class modulo $d$, we get that $M(s)$ is analytic for
$\textup{Re}(s)>0$ and has a meromorphic continuation to the whole
complex plane, with at most a simple pole at $s=0$. It is well-known
that the composition $M(-s)\circ M(s):I(\tau,s)\rightarrow I(\tau,s)$
is a scalar operator
\begin{equation}
M(-s)\circ M(s) = \mu_\tau(s)^{-1} \textup{id}, \label{eqn: composition-of-operators}
\end{equation}
where
\begin{equation}\label{eqn: the-contant-mu}
\mu_\tau(s)=c_\tau\dfrac{(1-q^{st})(1-q^{-st})}{(1-q^{-t(s+s_\tau)})
(1-q^{t(s-s_\tau)})},
\end{equation}
see \cite[Theorem 7.2 and Corollary 5.3]{aubert-plymen}.
Here $t$ is the number of unramified self-twists of $\tau$ (also
called the torsion number of $\tau$) and $c_\tau$ is a positive
constant. We denote by $s_\tau>0$ the reducibility point.
At $s=s_\tau$, the operator $M(s_\tau)$ has a non-trivial kernel
and cokernel. The image of $M(s_\tau)$ is the \textit{Speh}
representation $\textup{Sp}(\tau)$.

For $f_1\in I(\tau,s)$ and $f_2\in I(\tau,\overline{s})$, where
$\operatorname{Re}(s)>0$, \eqref{eqn: matrix-manipulation} and a
change of variables give
\begin{equation*}
  \int_{N_D} ((M(s)f_1)(wn),f_2(wn))\,dn
  =\int_{N_D}(f_1(wn),(M(\overline{s})f_2)(wn))\,dn.
\end{equation*}
Indeed, putting $F_i(y)=f_i(wn(y))$ and replacing $x$ by $x^{-1}$
in the intertwining integral, we get
\[
 (M(s)f_1)(wn(y))=\int_{D^\times} K_s(x) F_1(x+y)\,dx,
\]
where
\[
 K_s(x)=|x|_D^{s-d}T\circ(\tau(-x)\otimes\tau(x^{-1})).
\]
Since $\tau$ is unitary, $K_s(x)^*=K_{\bar s}(-x)$. Thus the
equality follows by changing $y$ to $x+y$ and $x$ to $-x$.
To justify the change in the order of integration, put
$a=\operatorname{Re}(s)$. By \eqref{eqn: matrix-manipulation},
$\|F_i(y)\|\ll(1+|y|_D)^{-a-d}$. Since at least one of
$|x+y|_D$ and $|y|_D$ is at least $|x|_D$, we get
\[
 \int_D\|F_1(x+y)\|\,\|F_2(y)\|\,dy
 \ll (1+|x|_D)^{-a-d},
\]
which is integrable against $|x|_D^{a-d}dx$.

The function $\phi(x):=((M(s)f_1)(x),f_2(x))$ satisfies
$\phi(px)=\Delta(p)^d\phi(x)$ for $p\in P_D$. For any such
function we have
\[
 \int_K\phi(k)\,dk=c\int_{N_D}\phi(wn)\,dn
\]
for some positive constant $c$ independent of $\phi$, by the
integration formula on $P_D\backslash G_D$.
Thus it follows that
\begin{equation}
    M(s)^* =  M(s) \quad \textup{for real $s>0$}.
    \label{eqn: relation-between-adjoint}
\end{equation}
Normalise the operator $M(s)$ by setting
$\widetilde{M}(s)=(1-q^{-st})M(s)$. Then 
$\widetilde{M}(0)$ is a
well-defined $G_D$-equivariant endomorphism of $I(\tau,0)$.
By \eqref{eqn: composition-of-operators} and
\eqref{eqn: the-contant-mu}, we have
\[
 \widetilde{M}(0)^2=c_\tau^{-1}(1-q^{-ts_\tau})^2\,\textup{id}.
\]
Since $I(\tau,0)$ is irreducible, $\widetilde{M}(0)=c_0\textup{id}$.
By \eqref{eqn: relation-between-adjoint},
$\widetilde{M}(s)^*=\widetilde{M}(s)$ for real $s\geq0$, by continuity,
and thus $c_0$ is a non-zero real number.
We now restrict $\widetilde{M}(s)$ to the finite-dimensional space of
$\Gamma(m)$-fixed vectors in the compact model. This space is independent
of $s$ and is preserved by $\widetilde{M}(s)$. As the eigenvalues of
$\widetilde{M}(s)$ vary continuously with $s$ and
$\mu_\tau(s)\neq 0$ for $s\in(0,s_\tau)$, it follows from
\eqref{eqn: composition-of-operators} that all the eigenvalues of
$\widetilde{M}(s)$ stay positive or negative in $(0,s_\tau)$ depending
on whether $c_0$ is positive or negative.
As $m$ varies, these spaces exhaust the compact model.
Since $(1-q^{-st})>0$ in the interval $(0,s_\tau)$, we get the
following lemma.
\begin{lemma}\label{lemma: eigenvalues-are-positive}
  For $s\in(0,s_\tau)$, the eigenvalues of $M(s)$ are non-zero
  real numbers and are either all positive or all negative.
\end{lemma}
\subsection{}
We now define a certain subspace of semi-invariants of $I(\tau,s)$,
following M\oe glin and Waldspurger
\cite[Sections~I.4 and~I.7]{degenerate_models}. Let
$\phi:F^\times\rightarrow G_D$ be the map
$t\mapsto\textup{diag}(t,t^{-1})$ and let
$Y=\left(\begin{smallmatrix}0&0\\1&0\end{smallmatrix}\right)$ be
a fixed nilpotent element in the Lie algebra
$\textup{Lie}(G_D)=M_2(D)$. For this choice of $\phi$ and $Y$,
taking into account the conductor of $\psi$, we put
\begin{equation}
  G_m'=\begin{pmatrix}1+\mathfrak{p}_D^{m+1}&\mathfrak{p}_D^{-m}\\
    \mathfrak{p}_D^{3m+1}&1+\mathfrak{p}_D^{m+1}
\end{pmatrix} \textup{ and }
\chi_m'\left(\begin{pmatrix}a&b\\c&d\end{pmatrix}\right)
=\psi(b),
\label{eqn: moeglin-waldspurger}
\end{equation}
where $m$ is large enough so that $\tau$ is trivial on
$1+\mathfrak p_D^{m+1}$. Since $\psi$ is trivial on $\mathfrak p_D$
and non-trivial on $\mathfrak o_D$, $\chi'_m$ is a character of
$G'_m$. Put $B_m=\mathfrak p_D^{-m}$. For a given $f\in I(\tau,s)$, define
\begin{equation*}
 I'_m(f):=\int_{N_D\cap G'_m}\chi'_m(n)^{-1}\,n\cdot f\,dn
 =\int_{B_m}\psi(-x)\,n(x)\cdot f\,dx.
\end{equation*}
Then a simple change of variables shows that
$\textup{Vol}(B_m)^{-1}I'_m$ is the projection onto the space of
$(N_D\cap G'_m,\chi'_m)$-semi-invariants. Also, it is clear that
$I'_m(f)(1)=0$.

It is well-known that $I(\tau,s)_{N_D,\psi_D}\simeq\tau\otimes\tau$,
see \cite[Proposition 7]{dipendra_jnt_division}. Using $I'_m$,
this isomorphism can be made explicit. Indeed, for any $f\in I(\tau,s)$, let
\begin{equation*}
 \lambda_s(f):= \lim_{r\rightarrow\infty} I'_r(f)(w)
 =\lim_{r\rightarrow\infty}\int_{B_r}\psi(-x)f(wn(x))\,dx.
\end{equation*}
The integral is independent of $r$ for $r$ sufficiently large,
depending on $f$. Indeed, for $|x|_D$ sufficiently large, we get
from \eqref{eqn: matrix-manipulation} that
\[
 f(wn(x))=|x|_D^{-s-d}(\tau(-x^{-1})\otimes\tau(x))f(1).
\]
By smoothness, the right hand side is unchanged on replacing $x$
by $x+u$ for $u\in\mathfrak o_D$. As $\psi$ is non-trivial on
$\mathfrak o_D$, the integral over each such shell is zero. A change
of variables shows that $\lambda_s$ factors through the twisted
Jacquet module and is equivariant for the diagonal copy of $D^\times$.

Furthermore, define $\widetilde{\lambda}_s:V_\tau\otimes V_\tau
\rightarrow I(\tau,s)$ by
$u\otimes v\mapsto\frac{1}{\textup{Vol}(B_m)}f^{(s)}_{u\otimes v}$.
Here
\begin{equation*}
     f^{(s)}_{u\otimes v}(g) = \begin{cases}
     \chi_m'(\gamma)\Delta(p)^{\frac{s+d}{2}}(\tau \otimes \tau )(p)(u\otimes v) & g = p w \gamma \in P_Dw G_m', \\
        0 & g \not\in P_DwG_m'.
        \end{cases}
\end{equation*}
We write $f^{(s)}_\xi$ for the above function, where
$\xi=u\otimes v$, and extend the definition by linearity.
Due to the decomposition $G'_m=P'_m V'_m$, where
$P'_m=P_D^-\cap G'_m$ and $V'_m=N_D\cap G'_m$, we have
$P_DwG'_m=P_DwV'_m$. Since $\chi'_m$ is trivial on $P'_m$ and
$wP'_mw^{-1}$ acts trivially on the inducing representation, the
map $\widetilde{\lambda}_s$ is well-defined. In particular,
\[
 f^{(s)}_\xi(wn(x))=1_{B_m}(x)\psi(x)\xi.
\]
It is easy to check that $\widetilde{\lambda}_s$ is a section for
$\lambda_s$, i.e., $\lambda_s\circ\widetilde{\lambda}_s$ is the
identity map on $V_\tau\otimes V_\tau$. Since $I(\tau,s)_{N_D,\psi_D}$ and $V_\tau\otimes V_\tau$ have
the same dimension, $\lambda_s$ induces the required isomorphism.

Conversely, let $h\in I(\tau,s)^{G'_m,\chi'_m}$. Then $h(1)=0$ and
$h(wn(x))=\psi(x)h(w)$ for $x\in B_m$. For $x\notin B_m$, fix
$u\in\mathfrak o_D$ such that $\psi(u)\neq1$ and put
$a^{-1}=1+ux^{-1}\in1+\mathfrak p_D^{m+1}$. Using the invariance
of $h$ under $\textup{diag}(a,1)$, we get
\[
 h(wn(x))=h(wn(a^{-1}x))=h(wn(x+u))=\psi(u)h(wn(x)).
\]
Thus $h=f^{(s)}_{h(w)}$. It follows that the natural projection
$I(\tau,s)^{G'_m,\chi'_m}\rightarrow I(\tau,s)_{N_D,\psi_D}$ is an
isomorphism.

\subsection{}
The next proposition concerns the effect of the intertwining operator on
the twisted Jacquet module.  We begin this analysis with the standard
observation that the integral
$$\int_{\mathcal K\setminus\{0\}}|x|_D^{s-d}\,dx$$
converges absolutely for ${\rm Re}(s)>0$ and any compact set
$\mathcal K\subset D$.

\begin{proposition}\label{prop: formula-for-the-intertwining-operator}
  Let $f\in I(\tau,s)$ be such that $\textup{Supp}(f)\subset P_DwN_D$.
  Put $\phi(x)=f(wn(x))$.
  Then, for $\textup{Re}(s)>0$ and all sufficiently large $m$,
  \begin{equation}
    \lambda_{-s}(M(s)f)=T\left(\left(\int_{B_m\setminus\{0\}}
    \psi(-x)|x|_D^{s-d}\,\tau(-x)\otimes\tau(x^{-1})\,dx\right)
    \lambda_s(f)\right).
  \end{equation}
\end{proposition}
\begin{proof}
  Since $\phi$ has compact support, we may choose $m$ large enough
  so that $\textup{Supp}(\phi)\subset B_m$ and the integral defining
  $\lambda_{-s}(M(s)f)$ has stabilised. From the definitions it follows that
  \begin{align*}
  \lambda_{-s}(M(s)f)
  &=\int_{B_m}\psi(-y)(M(s)f)(wn(y))\,dy\\
  &=T\int_{B_m}\int_D\psi(-y)f(wn(x)wn(y))\,dx\,dy.
  \end{align*}
From \eqref{eqn: matrix-manipulation} one gets, for $x\in D^\times$,
\[
 f(wn(x)wn(y))=|x|_D^{-s-d}(\tau(-x^{-1})\otimes\tau(x))
 f(wn(x^{-1}+y)).
\]
Making the change of variables $x\mapsto x^{-1}$ and using the
invariance of the measure $d^\times x=|x|_D^{-d}dx$ under this
transformation, we get
\[
 \lambda_{-s}(M(s)f)=T\int_{B_m}\int_{D^\times} F(x,y)\,dx\,dy,
\]
where, for $x\in D^\times$ and $y\in B_m$,
\[ F(x,y)=\psi(-y)|x|_D^{s-d}(\tau(-x)\otimes\tau(x^{-1}))
  \phi(x+y).\]
Since $y\in B_m$, it is clear that $x+y\in\textup{Supp}(\phi)$
only when $x\in B_m$. Hence
\begin{equation*}
 \int_{B_m}\int_{D^\times}\|F(x,y)\|\,dx\,dy
 \leq\|\phi\|_1\int_{B_m\setminus\{0\}}|x|_D^{\operatorname{Re}(s)-d}\,dx
 <\infty,
\end{equation*}
which shows that Fubini's theorem can be applied. By changing the
order of integration and putting $z=x+y$, one gets
\begin{align*}
 \lambda_{-s}(M(s)f)
 &=T\int_{B_m\setminus\{0\}}|x|_D^{s-d}(\tau(-x)\otimes\tau(x^{-1}))
 \int_{B_m}\psi(-y)f(wn(x+y))\,dy\,dx\\
 &=T\int_{B_m\setminus\{0\}}\psi(x)|x|_D^{s-d}
 (\tau(-x)\otimes\tau(x^{-1}))\lambda_s(f)\,dx\\
 &=T\int_{B_m\setminus\{0\}}\psi(-x)|x|_D^{s-d}
 (\tau(-x)\otimes\tau(x^{-1}))\lambda_s(f)\,dx.
\end{align*}
The last equality follows on replacing $x$ by $-x$, since $\tau(-1)$
is a scalar.
\end{proof}

From Proposition~\ref{prop: formula-for-the-intertwining-operator}
and the identifications of $I(\tau,\pm s)_{N_D,\psi_D}$ with
$\tau\otimes\tau$ through $\lambda_{\pm s}$, we get that the map
induced by $M(s)$ is
\[
 M(s)_{N_D,\psi_D}=\lambda_{-s}\circ M(s)\circ\widetilde{\lambda}_s.
\]
Thus, for $\mathrm{Re}(s)>0$, we have
\begin{equation}\label{main_operator}
 M(s)_{N_D,\psi_D}(u\otimes v)
 =\int_{\mathfrak p_D^{-m}\setminus\{0\}}
 \psi(-x)|x|_D^{s-d}\,\tau(x^{-1})v\otimes\tau(-x)u\,dx,
\end{equation}
for all sufficiently large $m$. Indeed, we may fix the section
$\widetilde{\lambda}_s$ and apply the proposition to the images of
the elements of a basis of $V_\tau\otimes V_\tau$.
The following lemma helps to compute the trace of the above map.
\begin{lemma}\label{lemma: main-lemma}
    Let $L$ be a maximal subfield of $D$, separable over $F$.
    Let $W$ be the orthogonal complement of $L$ in $D$ for the reduced
    trace pairing $(a,b)\mapsto\Trd(ab)$. Let
    $f:D^\times\rightarrow\mathbb C$ be a locally constant function such that
    \begin{enumerate}
        \item $f(w)=0$ for all $w\in W\setminus\{0\}$,
        \item $f(tx)=f(x)$ for all $t\in L^\times$ and $x\in D^\times$.
    \end{enumerate}
    Then there exists an integer $N_0$, depending on $f$
    and $\psi_0$, such that
    \begin{equation}\label{melin_transform}
    \int_{\mathfrak{p}_D^{-m}\setminus\{0\}}\psi(-x)|x|_D^{1-d}f(x)\,dx=0
    \end{equation}
    for all $m\geq N_0$.
\end{lemma}
\begin{proof}
As $L/F$ is separable, the restriction of the trace pairing to $L$
is non-degenerate. Thus $D=L\oplus W$ and $W$ is a left $L$-vector
space of dimension $d-1$. Moreover, $f$ is bounded, as it factors
through the compact space $F^\times\backslash D^\times$. Hence the
integral in \eqref{melin_transform} converges absolutely.
Write $x=t+w$, where $t\in L$ and $w\in W$. Choose Haar measures
on $L$ and $W$ so that $dx=dt\,dw$.
For $t\neq 0$, using $\Trd(w)=0$, we have
\[
 \psi(-x)|x|_{D}^{1-d}f(x)
 =\psi(-t)|t|_D^{1-d}|1+t^{-1}w|_D^{1-d}f(1+t^{-1}w).
\]
This suggests the change of variable $w_1=t^{-1}w$.
Since $|t|_L=|t|_D$, we have
$dw_1=|t|_L^{1-d}dw=|t|_D^{1-d}dw$.

Before we evaluate the integral \eqref{melin_transform}, we first prove that
the function $w\mapsto f(1+w)$ is compactly supported in $W$.
Let $A$ be the set $(W\cap\mathfrak{o}_D)\setminus\varpi_L(W\cap\mathfrak{o}_D)$,
where $\varpi_L$ is a uniformiser of $L$. Since $A$ is compact
and $f$ vanishes on $A$, we have $f(t'+w')=0$ for all $w'\in A$
and all sufficiently small $t'\in L$.
For $|w|_D$ sufficiently large, we write $w=(t')^{-1}w'$, where $w'\in A$
and $|t'|_D$ is sufficiently small, to get that
$$f(1+w)=f(t'+w')=0.$$
This shows that $g(w)=f(1+w)$ has compact support.
Choose a compact subset $C$ of $W$ containing the support of $g$.
Since $\psi|_L=\psi_0\circ{\rm Tr}_{L/F}$ is non-trivial, we may
fix an element $a\in L$ such that $\psi(a)\neq 1$. There exists an
$N_0$ such that $a(1+C)\subset\mathfrak p_{D}^{-N_0}$.
Assume that $m\geq N_0$. For each $w_1\in C$, the compact open additive subgroup
$$C_m(w_1)=\{t\in L:t(1+w_1)\in\mathfrak{p}_D^{-m}\}$$
contains $a$. Hence, making the above change of variable, we get
\begin{align*}
 \int_{\mathfrak{p}_D^{-m}\setminus\{0\}}\psi(-x)|x|_D^{1-d}f(x)\,dx
 &=\int_{C}|1+w_1|_D^{1-d}f(1+w_1)
 \left(\int_{C_m(w_1)}\psi(-t)\,dt\right)dw_1\\
 &=0.
\end{align*}
Indeed, the restriction of $\psi$ to $C_m(w_1)$ is non-trivial.
\end{proof}

\subsection{}
Before proceeding further, we note the following special property of quaternionic and cubic division algebras.
\begin{lemma}\label{lemma: special_conjugations}
Let $D$ be a central division algebra over $F$ of degree $d$. Let
  $y\in D^\times$ and $0\neq x\in F[y]^{\perp}$, where $\perp$ is with
  respect to the reduced trace pairing $(a,b)\mapsto \Trd(ab)$.
  \begin{itemize}
      \item[(1)] If $d=2$, then $xyx^{-1}y=\Nrd(y)$.
      \item[(2)] If $d=3$ and $\operatorname{char}(F)\neq3$, then $xyx^{-1}y$ is conjugate to $\Nrd(y)y^{-1}$.
  \end{itemize}
    \end{lemma}
\begin{proof}
  (1) Let $x\mapsto\overline x$ be the canonical involution of $D$. We have $\Trd(x)=x+\overline{x}=0$ and
  $\Trd(xy)=xy+\overline{xy}=xy+\overline{y}\hspace{.5mm}\overline{x}=0$. Hence
  $xy=-\overline{y}\hspace{.5mm}\overline{x}=\overline{y}x$. Thus
  $xyx^{-1}y=\overline{y}y=\Nrd(y)$.

(2)
Let $z=xyx^{-1}y$ and $z'=\Nrd(y)y^{-1}$. If $y\in F$, then
$z=z'=y^2$. So, assume that $y\notin F$.
Then $E=F[y]$ is a separable cubic extension of $F$, since
$\operatorname{char}(F)\neq3$. We show that $z$ and
$z'$ have the same reduced characteristic polynomial over $F$.
Recall that the reduced characteristic polynomial of $a\in D^\times$ is
\[
 X^3-\Trd(a)X^2+\Nrd(a)\Trd(a^{-1})X-\Nrd(a).
\]
The multiplicativity of $\Nrd$
gives
\[\Nrd(z)=\Nrd(y)^2=\Nrd(y)^3\Nrd(y)^{-1}=\Nrd(\Nrd(y))\Nrd(y^{-1})=\Nrd(z').\]
To show the equality of the reduced traces, note that over an algebraic closure
$\overline F$ of $F$, we have
$D\otimes_F\overline F\cong M_3(\overline F)$. Choosing a suitable
basis, we may write
$y=\mathrm{diag}(y_1,y_2,y_3)\in M_3(\overline F)$, where
$y_1,y_2,y_3$ are the distinct conjugates of $y$. Write $x=(x_{ij})\in
M_3(\overline F)$.
Since $x\in E^\perp$, we have $\Trd(x)=\Trd(xy)=\Trd(xy^2)=0$,
that is, $\sum_i x_{ii}=\sum_i x_{ii}y_i=\sum_i x_{ii}y_i^2=0$.
As the Vandermonde determinant is non-zero, we get $x_{ii}=0$ for each $i$.
So we have
\[
  \Trd(z)=\sum_{i\neq j}
  c_{ij}\,y_iy_j,\hspace{3mm}\text{where}\hspace{3mm}c_{ij}=x_{ij}(x^{-1})_{ji}.
\]
Writing
\[
x=\begin{pmatrix}0&a&b\\ c&0&d\\ e&f&0\end{pmatrix},
\]
we get $\det x = ade+bcf$. Hence
$
c_{12}=\frac{ade}{\det x}, c_{21}=\frac{bcf}{\det x}
$
and so $c_{12}+c_{21}=1$. The same computation applies to every pair of distinct indices. Therefore
\[
\Trd(z)=\sum_{i<j} y_iy_j=\Nrd(y)\Trd(y^{-1})=\Trd(\Nrd(y)y^{-1})=\Trd(z').
\]
Applying this computation to $y^{-1}$ in place of $y$ and using
the cyclicity of the reduced trace, we get
\[\Trd(z^{-1})=\Trd(xy^{-1}x^{-1}y^{-1})=\Nrd(y^{-1})\Trd(y)=\Trd(z'^{-1}).\]

Thus, $z$ and $z'$ have the same reduced characteristic polynomial.
Since $z'\notin F$, this polynomial is irreducible. Hence it is the
minimal polynomial of both $z$ and $z'$. Now, the map
$z\mapsto z'$ defines an $F$-isomorphism $F[z]\rightarrow F[z']$.
By the Skolem--Noether theorem, this isomorphism extends to an
inner automorphism of $D$.
\end{proof}

\subsection{}
By Lemma~\ref{lemma: eigenvalues-are-positive}, all the eigenvalues
of $M(s)$ remain positive or negative when $s$ is real and
$0<s<s_\tau$. Therefore, on taking the limit as $s\to s_\tau$
on each space of $\Gamma(m)$-fixed vectors, we get that
$M(s_\tau)$ is either positive semi-definite or negative semi-definite.

For real $s>0$, put $A_s=M(s)_{N_D,\psi_D}$. We now show
that the same holds for $A_{s_\tau}$. Since $M(s)$ maps $(G'_m,\chi'_m)$-semi-invariants to
$(G'_m,\chi'_m)$-semi-invariants, we get, for $\xi\in V_\tau\otimes V_\tau$,
\[
 M(s)f^{(s)}_\xi=f^{(-s)}_{A_s\xi}.
\]
Indeed, on applying $\lambda_{-s}$, both sides give
$\textup{Vol}(B_m)A_s\xi$. Thus, for real $s>0$ and
$\xi,\eta\in V_\tau\otimes V_\tau$, the integration formula of
Section~\ref{section: intertwining-operators} gives
\[
 (M(s)f^{(s)}_\xi,f^{(s)}_\eta)
 =c\int_{B_m}(\psi(x)A_s\xi,\psi(x)\eta)\,dx
 =c\,\textup{Vol}(B_m)(A_s\xi,\eta).
\]
As $c>0$, it follows that the eigenvalues of
$M(s_\tau)_{N_D,\psi_D}$ are all non-negative or non-positive real
numbers.

In the two applications below, $d=2$ or $3$ and $\dim\tau>1$.
In either case $s_\tau=1$. Indeed, the length of the segment
corresponding to the Jacquet--Langlands transfer of $\tau$ is
$s_\tau$ and divides $d$ \cite[Section~2.4]{sheth-nadimpalli}.
Since $d$ is prime, the only other possibility is $s_\tau=d$,
in which case $\tau$ is a character.

We claim that
\begin{equation}
\textup{Tr}(M(s_\tau)_{N_D,\psi_D})\neq 0.
\label{tr of induced map on tjm is nonzero}
\end{equation}
Recall that if $A,B:V\rightarrow V$
are two linear maps on a finite-dimensional vector space $V$, and
$T:V\otimes V\rightarrow V\otimes V$ is the flip operator
$u\otimes v\mapsto v\otimes u$, then
\begin{equation}
\textup{Tr}(T\circ(A\otimes B))=\textup{Tr}(AB). \label{eqn: linear-algebra-result}
\end{equation}
For $y\in D^\times$, put $R(y)=\tau(y)\otimes\tau(y)$ and
$f_y(x)=\textup{Tr}(\tau(-xyx^{-1}y))$ for $x\in D^\times$.
From \eqref{main_operator} and \eqref{eqn: linear-algebra-result},
we get, for all sufficiently large $m$,
\[
 \textup{Tr}(R(y)A_1)=
 \int_{B_m\setminus\{0\}}\psi(-x)|x|_D^{1-d}f_y(x)\,dx.
\]
Taking $y=1$, we get $\textup{Tr}(A_1)=\omega_\tau(-1)\dim(\tau)\,J$,
where
\[
 J=\int_{B_m\setminus\{0\}}\psi(-x)|x|_D^{1-d}\,dx
 =-q^{-d}+(1-q^{-d})\sum_{j=1}^\infty q^{-j}
 =\frac{q^{-1}-q^{-d}}{1-q^{-1}}\neq0.
\]
Indeed, the integral of $\psi(-x)$ over each shell outside
$\mathfrak o_D$ is zero and that over $\mathfrak o_D^\times$ is
$-q^{-d}$. This proves \eqref{tr of induced map on tjm is nonzero}.

Let $\sigma$ be an irreducible smooth representation of $D^\times$
with central character $\omega_\tau^2$ and character $\chi_\sigma$.
The projection onto the $\sigma$-isotypic component of
$\tau\otimes\tau$ is given by
\[
 e_\sigma=\dim(\sigma)\int_{D^\times/F^\times}
 \chi_\sigma(y^{-1})R(y)\,dy,
\]
where $D^\times/F^\times$ has volume $1$. Note that the integrand
is well-defined on $D^\times/F^\times$. Since $A_1$ commutes with
$e_\sigma$ and is semi-definite, the equality
$\textup{Tr}(e_\sigma A_1)=\textup{Tr}(A_1)$ implies that $A_1$
vanishes on the kernel of $e_\sigma$. Thus its image, which is
$\textup{Sp}(\tau)_{N_D,\psi_D}$ by exactness of the twisted Jacquet
functor, is $\sigma$-isotypic.

In proving the following two theorems, we may assume that $\tau$
is unitary. Indeed, on replacing $\tau$ by $\tau\nu_D^a$ for
$a\in\mathbb R$, both sides of the asserted isomorphisms are twisted
by $\nu_D^{2a}$.

With these observations, we first reprove the following theorem, conjectured by D.~Prasad and proved by Gan and Takeda in \cite{Gan_takeda_shalika}.
\begin{theorem}[D. Prasad, Gan and Takeda]
Let $D$ be the quaternionic division algebra over $F$ and let
$\tau$ be an irreducible smooth representation of $D^\times$
with central character $\omega_\tau$ and $\dim\tau>1$. Then,
as $D^\times$-representations,
\label{thm: main-theorem-d-is-2}
\begin{equation*}
    {\rm Sp}(\tau)_{N_D,\psi_D}\simeq\omega_\tau\circ\textup{Nr}_{D/F}.
\end{equation*}
\end{theorem}
\begin{proof}
It is well-known that $\textup{dim}(\textup{Sp}(\tau)_{N_D,\psi_D})=1$,
cf.~\cite[the proof of Theorem 3.1]{sheth-nadimpalli}.
Hence it is enough to prove that
$\textup{Tr}(e_\sigma A_1)\neq0$, where $\sigma=\omega_\tau\circ\Nrd$.

For a fixed $y\in D^\times\setminus F^\times$ such that $L=F[y]$
is separable over $F$, let $W=L^\perp$ with respect to the reduced
trace pairing. It is clear that $f_y$ is constant on $W\setminus\{0\}$.
Indeed, by Lemma~\ref{lemma: special_conjugations}~(1), we have
\[
 f_y(x)=\textup{Tr}(\tau(-\Nrd(y)))
 =\omega_\tau(-1)\dim(\tau)\,\sigma(y)
\]
for any $x\in W\setminus\{0\}$. Also, $f_y(tx)=f_y(x)$ for
$t\in L^\times$ and $x\in D^\times$, since $t$ commutes with $y$.
Taking $f(x)=f_y(x)-\omega_\tau(-1)\dim(\tau)\,\sigma(y)$
in Lemma~\ref{lemma: main-lemma}, we get
\[
 \textup{Tr}(R(y)A_1)=\omega_\tau(-1)\dim(\tau)\,\sigma(y)J
 =\sigma(y)\textup{Tr}(A_1).
\]
Here $m$ may be chosen sufficiently large for each fixed $y$,
since the left hand side is independent of $m$. By local constancy
and the density of the regular semisimple elements, this equality
holds for every $y\in D^\times$. Thus
\[
 \textup{Tr}(e_\sigma A_1)=\int_{D^\times/F^\times}
 \sigma(y^{-1})\textup{Tr}(R(y)A_1)\,dy
 =\textup{Tr}(A_1)\neq0,
\]
where the last inequality follows from
\eqref{tr of induced map on tjm is nonzero}.
\end{proof}

For a cubic division algebra $D$, we obtain the following theorem.

\begin{theorem}
Let $F$ be a non-Archimedean local field with
characteristic not equal to $3$.
Let $D$ be a division algebra over $F$ of degree $3$,
and let $\tau$ be an irreducible smooth
representation of $D^\times$ with $\dim\tau>1$.
Then, as $D^\times$-representations,
$${\rm Sp}(\tau)_{N_D,\psi_D}\simeq
\bigl((\omega_\tau\circ{\rm Nr}_{D/F})\otimes\tau^\vee\bigr)^{\oplus m}$$
for some integer $m>0$. \label{thm: main-theorem-d-is-3}
\end{theorem}
\begin{proof}
We proceed as in the proof of Theorem~\ref{thm: main-theorem-d-is-2}
by taking the idempotent $e_\sigma$ for
$\sigma=(\omega_\tau\circ\Nrd)\otimes\tau^\vee$. For
$y\in D^\times\setminus F^\times$, put $L=F[y]$ and $W=L^\perp$.
By Lemma~\ref{lemma: special_conjugations}~(2), for $x\in W\setminus\{0\}$,
we get
\[
 f_y(x)=\textup{Tr}(\tau(-\Nrd(y)y^{-1}))
 =\omega_\tau(-1)\chi_\sigma(y).
\]
As before, $f_y(tx)=f_y(x)$ for $t\in L^\times$.
Applying Lemma~\ref{lemma: main-lemma} to
$f_y-\omega_\tau(-1)\chi_\sigma(y)$ and using local constancy,
we get
\[
 \textup{Tr}(R(y)A_1)=\omega_\tau(-1)J\chi_\sigma(y)
 \quad\text{for all }y\in D^\times.
\]
Since $\dim\sigma=\dim\tau$ and
$\int_{D^\times/F^\times}\chi_\sigma(y^{-1})\chi_\sigma(y)\,dy=1$
by Schur orthogonality, we get
\begin{equation}
 {\rm Tr}(e_\sigma\circ M(s_\tau)_{N_D,\psi_D})
 =\dim(\sigma)\omega_\tau(-1)J
 ={\rm Tr}(M(s_\tau)_{N_D,\psi_D})\neq0.
\end{equation}
Hence the image of $M(s_\tau)_{N_D,\psi_D}$ is non-zero and
$\sigma$-isotypic. This proves the theorem.
\end{proof}

In the next two sections, we consider the multiplicity $m$.
In Section~\ref{section_character_comparisions}, we use character
comparison to prove that $m=1$ in the $p$-adic case for $p\neq2,3$.
In Section~\ref{section_tate_cohomology}, we use Tate cohomology
to treat the case where $F$ has positive characteristic $p\neq3$.

    \section{Character of the twisted Jacquet module}
    \label{section_character_comparisions}
In this section, we assume that $F$ is a $p$-adic field.
We give the proof for $p\neq 2$.
Let $\delta$ be a cuspidal representation of ${\rm
GL}_3(F)$,
and let $\tau$ be an irreducible representation of $D^\times$
which corresponds to $\delta$ via the Jacquet--Langlands
correspondence. We use the notation $u(\delta,2)$ of Section~\ref{definitions_bz}
and ${\rm Sp}(\tau)$ of the introduction.
We will first show that the characters of
 $u(\delta, 2)_{N, \psi}$ and ${\rm Sp}(\tau)_{N_D, \psi_D}$
 are equal on matching elliptic regular semisimple elements.
 This shows that ${\rm Sp}(\tau)_{N_D, \psi_D}$ is irreducible and, for $p\neq3$,
 $u(\delta, 2)_{N, \psi}$ is
 isomorphic to $(\omega_\delta\circ {\rm det})\otimes\delta^\vee$.

\subsection{}
We will follow the notation introduced in Section \ref{notations}.
Additionally, we need the Weyl discriminant of an algebraic group $H$.
Let $x\in H$, and let $C_H(x)$ be the centralizer of $x$. Let $\mathfrak{h}$
be the Lie algebra of $H$, and let $\mathfrak{h}_x$ be the Lie algebra of
$C_H(x)^0$. The Weyl discriminant $D^H(x)$ is defined to be
$$D^H(x)=|{\rm det}(1-\mathrm{Ad}(x))_{|\mathfrak{h}/\mathfrak{h}_x}|_F.$$
Let $M$ be a subgroup of $H$ containing $x$. We denote by $D^{H/M}(x)$
the function $D^H(x)D^M(x)^{-1}$.  Consider an element
$x\in D^\times\setminus F^\times$, and let $x'$ be an elliptic
regular semisimple element of ${\rm GL}_3(F)$ whose characteristic
polynomial is the reduced characteristic polynomial of $x$. The centralizers of $x$ and
$x'$ in $G_D$ and $G$, respectively, are isomorphic to ${\rm GL}_2(E)$, where $E=F[x]$. We consider
the local character expansions of irreducible smooth representations
$\pi_D$ and $\pi$ of $G_D$ and $G$ respectively. For regular semisimple $X$ in a
neighbourhood of zero of $\mathfrak{gl}_2(E)$, we have
\begin{equation}\label{germ_semisimple_elliptic_D}
    \Theta_{\pi_D}(x{\rm exp}(X))=c_{\pi_D, \mathcal{O}_0}(x)+
c_{\pi_D, \mathcal{O}_{\rm reg}}(x)\widehat{\mu}_{\mathcal{O}_{{\rm reg}}}(X),
\end{equation}
and
\begin{equation}\label{germ_semisimple_elliptic_F}
\Theta_{\pi}(x'{\rm exp}(X))=c_{\pi, \mathcal{O}_0}(x')+
c_{\pi, \mathcal{O}_{\rm reg}}(x')\widehat{\mu}_{\mathcal{O}_{{\rm reg}}}(X),
\end{equation}
where $\mathcal{O}_0$ and $\mathcal{O}_{\rm reg}$
are the nilpotent orbits of $\mathfrak{gl}_2(E)$ containing
zero and a regular element respectively.
We use the same trace pairing and orbital measures on the two centralizers.
The character of the
$D^\times$-representation
${\rm Sp}(\tau)_{N_D, \psi_D}$
can be deduced from the general result on the character of
generalised twisted Jacquet modules for minimal parabolic subgroups
proved in \cite[Proposition A.1]{raphael_duke_shalika}, and in our case
we have the equality
\begin{equation}\label{germ_non_split}
    \Theta_{{\rm Sp}(\tau)_{N_D, \psi_D}}(x)=
D^{G_D/M_D}(x)^{1/2}c_{{\rm Sp}(\tau), \mathcal{O}_{\rm reg}}(x).
\end{equation}
Since $u(\delta, 2)_{N, \psi}$ is irreducible as a representation of
${\rm GL}_3(F)$, the arguments in the proof of \cite[Proposition
A.1]{raphael_duke_shalika}, with minor modifications, give the
character of $u(\delta, 2)_{N, \psi}$ at an elliptic regular
semisimple element of ${\rm GL}_3(F)$. Since the result is the main
character comparison step for lifting the inner forms result to the
split case, we give a complete proof here. In the following
proposition, we assume that $p\neq 2$. We expect that the necessary
modifications for $p=2$ are similar to the work of Sandeep in
\cite{sandeep_p_2}.
\begin{proposition}\label{split_char_shalika}
Assume that $p\neq 2$.
Let $(\pi,V)$ be an irreducible smooth representation of ${\rm GL}_6(F)$.
Assume that $\pi_{N,\psi}$ has finite length as a representation of
${\rm GL}_3(F)$. Let $x$ be an elliptic regular semisimple element of
${\rm GL}_3(F)$. The character of $\pi_{N,\psi}$ is given by
\begin{equation}\label{germ_split}
 \Theta_{\pi_{N,\psi}}(x)
 =D^{G/M}(\iota(x))^{1/2}
   c_{\pi,\mathcal O_{\rm reg}}(\iota(x)).
\end{equation}
\end{proposition}
\begin{proof}
Let $\iota:{\rm GL}_3(F)\rightarrow {\rm GL}_6(F)$ be the diagonal embedding.
The image is denoted by $M_0$.
We write $x$ for $\iota(x)$ when we regard it as an element of $G$.
Let $\mathfrak g$ be the Lie algebra $\mathfrak{gl}_6(F)$, and put
$$
 Y=\begin{pmatrix}0&0\\I_3&0\end{pmatrix}.$$
 Let
 $$\phi:\mathbb G_m\longrightarrow {\rm GL}_6,\
 t\mapsto\begin{pmatrix}tI_3&0\\0&t^{-1}I_3\end{pmatrix}
$$
be the one-parameter subgroup such that ${\rm Ad}(\phi(t))Y=t^{-2}Y$.
The centralizer of $Y$ is of the form
$$
 \mathfrak{g}_Y=
 \left\{\begin{pmatrix}A&0\\C&A\end{pmatrix}:A,C\in M_3(F)\right\}.
$$
Let $\mathfrak g=\bigoplus_i\mathfrak g_i$ be the decomposition for the
adjoint action of $\phi$. We have $\mathfrak g_1=0$,
$\mathfrak g^-:=\bigoplus_{i\leq0}\mathfrak g_i$ is the lower block
triangular parabolic subalgebra, and $\mathfrak g_2=\mathfrak n$ is the
upper block nilpotent subalgebra of type $(3,3)$.
The space
$$
 \mathcal W=
 \left\{\begin{pmatrix}A&B\\0&0\end{pmatrix}:A,B\in M_3(F)\right\}
$$
is a $\phi$-stable and $x$-stable complement of $\mathfrak g_Y$ in $\mathfrak g$.
We set $\mathcal{W}_i=\mathcal{W}\cap \mathfrak{g}_i$,
and note that $\mathcal{W}_2=\mathfrak{n}={\rm Lie}(N)$.
With $\langle Z,Z'\rangle={\rm Tr}(ZZ')$, the form
$$
 B_Y(Z,Z')=\langle Y,[Z,Z']\rangle, Z,Z'\in\mathfrak g
$$
is a non-degenerate symplectic pairing on $\mathcal W$.
We denote by $\mathfrak g_x$ the centralizer of $x$ and set
$\mathfrak g^x=({\rm Ad}(x)-1)\mathfrak g$. Thus
$\mathfrak g=\mathfrak g_x\oplus\mathfrak g^x$.
For a subset $S$ of $\mathfrak{g}$, we denote by $S_x$ and
$S^x$ the intersections $\mathfrak{g}_x\cap S$ and
$\mathfrak{g}^x\cap S$, respectively. We write
$S^{x,-}=S^x\cap\mathcal W_0$ and $S^{x,2}=S^x\cap\mathcal W_2$,
and similarly for $S_x^-$ and $S_x^2$.

We choose a $\phi$-adapted and ${\rm Ad}(x)$-stable lattice in
$\mathfrak g$. Note that $\mathcal W^{x,-}$ and $\mathcal W^{x,2}$
(resp. $\mathcal W_x^-$ and $\mathcal W_x^2$) have a perfect pairing
under $B_Y$. Since ${\rm Ad}(x)$ is compact, we may choose a stable
lattice $\mathcal L^{x,-}$ and its dual lattice $\mathcal L^{x,2}$
for $\psi_0\circ B_Y$. We make similar choices of
$\mathcal L_x^-$ and $\mathcal L_x^2$. Pick an ${\rm Ad}(x)$-stable
lattice $\mathcal L_Y\subset\mathfrak g_Y$ such that
$$
 \mathcal{L}_Y=(\mathcal{L}_Y\cap\mathfrak{g}_{-2})
                   \oplus(\mathcal{L}_Y\cap\mathfrak{g}_0),\ \
 \mathcal{L}_Y=(\mathcal{L}_Y\cap\mathfrak{g}_x)
                   \oplus(\mathcal{L}_Y\cap\mathfrak{g}^x).
$$
We set
$$
 \mathcal{L}=\mathcal{L}_x^-\oplus\mathcal{L}_x^2\oplus\mathcal{L}_Y
                 \oplus\mathcal{L}^{x,2}\oplus\mathcal{L}^{x,-}.
$$
For large enough $n$, we set
\[
 G_n=\exp(\varpi_F^n\mathcal L),\ 
 G_n'=t^{-n}G_nt^n,\  t=\phi(\varpi_F).
\]
Let $\xi_n$ and $\xi_n'$ be the characters
$$
 \xi_n(\exp X)
 =\psi_0\left(\varpi_F^{-2n}
       \left\langle Y,X\right\rangle\right),\
       X\in\varpi_F^n\mathcal L,$$
 $$\xi_n'(\gamma)=\xi_n(t^n\gamma t^{-n}),\ \gamma\in G_n'.
$$
We set $V_n'=\pi(e_n')V$, where $e_n'$ and $e_n$ are the idempotents
 $$e_{n}(\gamma)=\begin{cases}
     \dfrac{1}{{\rm Vol}(G_n)}\xi_n(\gamma^{-1})& \text{If}\  \gamma\in G_n\\
     0&\  \text{otherwise},
 \end{cases}$$
 and
 $$e_{n}'(\gamma)=\begin{cases}
     \dfrac{1}{{\rm Vol}(G_n)}\xi_n'(\gamma^{-1})& \text{If}\  \gamma\in G_n'\\
     0&\  \text{otherwise}.
   \end{cases}$$ Note that ${\rm vol}(G_n')={\rm vol}(G_n)$.  The
   following lemma is where we approximate the twisted Jacquet module
   $V_{N, \psi}$ with the elements from $V_n'$. This is more delicate
   than the case where $V_{N, \psi}$ is finite dimensional.  Here
   $P^-$ denotes the opposite parabolic.
\begin{lemma}\label{shalika-approximation}
Let $K$ be a compact open subgroup of $M_0$, normalized
by $x$, and assume that $K$
normalizes $\mathcal L$.
There exists an integer $m_K$ such that
$$
 (V_n')^K\simeq V_{N, \psi}^K, \ n\geq m_K.
$$
\end{lemma}
\begin{proof}
    Let $(v_1, v_2, \dots, v_k)$ form a basis of
    $V_{N,\psi}^K$. Choose lifts $\widetilde v_i$ in $V$ and replace
    them by their $K$-averages. For all sufficiently large $n$,
    $G_n'=(G_n'\cap N)(G_n'\cap P^-)$, by the decomposition of
    $\mathcal L$ and the inverse function theorem. Since $G_n'\cap P^-$
    shrinks to the identity and $\xi_n'$ is trivial on it, the vectors
    $\pi(e_n')\widetilde v_i\in (V_n')^K$ map to $v_i$ under the
    quotient map. Here we use that $\xi_n'=\psi$ on $G_n'\cap N$.
    We will now prove the eventual injectivity of the
    map
    $$p:V_n'\rightarrow V_{N, \psi}.$$
    Although the above result is similar to
  M{\oe}glin and Waldspurger's Lemma \cite[Lemma I.15]{degenerate_models},
    we cannot use their result in our context,
    as they require maximality of $Y$ in the Whittaker
    support. The eventual injectivity is simpler in our case.
    Let $\mathcal{L}\cap \mathfrak{n}=\Lambda$.
    Identifying the two blocks with $M_3(F)$, we have
    $\Lambda^\vee=\mathcal{L}\cap\mathcal{W}_0$ for the pairing
    $(A,B)\mapsto\psi_0({\rm Tr}(AB))$.
    For all sufficiently large $n$, we have
    $$\begin{pmatrix}I_3+\varpi_F^n\Lambda^\vee&0\\
    0&I_3\end{pmatrix}\subset G_n'.$$
    We set
    $$N(-n)=\begin{pmatrix}I_3&\varpi_F^{-n}\Lambda\\
    0&I_3\end{pmatrix}=G_n'\cap N.$$
    Note that $\xi_n'(u)=\psi(u)$ for all $u\in G_n'\cap N$,
    and $\xi_n'(m)=1$, for all $m\in M\cap G_n'$.
    If $v\in V_n'$ and $p(v)=0$, then we get that
    $$\int_{N(-m)}\psi(u)^{-1}\pi(u)v\,du=0$$
    for some $m\geq n$. We set
    $$Q=\begin{pmatrix}{\rm GL}_3(F)&0\\0&I_3\end{pmatrix}.$$
    By duality, the characters of $N(-m)$ extending $\psi|_{N(-n)}$
    are $n(B)\mapsto\psi_0({\rm Tr}((I_3+A)B))$ with
    $A\in\varpi_F^n\Lambda^\vee$. For large $n$, $I_3+A$ preserves
    $\Lambda$, and $\mathrm{diag}(I_3+A,I_3)\in G_n'\cap Q$ fixes $v$.
    Thus, by conjugation, the above integral vanishes for every such
    character. These are the only characters occurring in $v$, and hence
    $v=0$. This proves the lemma.
    \end{proof}

We will consider the integral
\begin{equation}
 F_n(x)=\int_G\Theta_\pi(x\gamma)e_n'(\gamma)d\gamma
       =\int_G\Theta_\pi(x\gamma)e_n(\gamma)d\gamma,
\end{equation}
where the last equality follows since $x$ commutes with $t$.
Let $K$ be a sufficiently small compact open
subgroup of $M_0$ such that $x$ normalises $K$,
$K$ normalises $\mathcal L$, and $\Theta_{\pi_{N,\psi}}$ is constant
on $xK\subset M_0^{\rm reg}$. Now for $n\geq m_K$ as in the above
lemma, since the quotient map commutes with $x$, we have
\begin{equation}\label{averaged_character}
\begin{aligned}
 \Theta_{\pi_{N,\psi}}(x)
 &={\rm Tr}(\pi_{N,\psi}(x)|V_{N,\psi}^K)
 ={\rm Tr}(\pi(x)|(V_n')^K)\\
 &=\frac1{{\rm vol}(K)}\int_K F_n(xk)\,dk.
\end{aligned}
\end{equation}

Thus, we need the following calculation uniformly in a neighbourhood
of $x$ in $M_0$. Indeed, if we shrink $K$ depending on $n$, we may
no longer have $n\geq m_K$.

Put $T=(M_0)_x$.
Since $x$ is elliptic regular, we have
$T\simeq E^\times$ and $G_x\simeq{\rm GL}_2(E)$, and $T$
is central in $G_x$.
Let $K_0$ be a compact open subgroup of $M_0$ normalizing
$\mathcal L$. We choose a sufficiently small compact open
subgroup $T_0$ of $T$, contained in $K_0$.
Since $x$ is regular in $M_0$, the map
$$
 K_0\times T_0\rightarrow M_0,\
 (h,z)\mapsto hxzh^{-1}
$$
has image containing a neighbourhood of $x$.
Elements of $K_0$ preserve $Y$, the grading
defined by $\phi$, and $\mathcal L$, and hence preserve
$e_n'$. Thus
$$
 F_n(hxzh^{-1})=F_n(xz).
$$
Thus it suffices to consider $xz$ for $z\in T_0$. After shrinking $T_0$,
we have
$$
 \mathfrak{g}_{xz}=\mathfrak{g}_x,\
 \mathfrak{g}^{xz}=\mathfrak g^x.
$$
Set
\[
 A_z=(1-{\rm Ad}((xz)^{-1}))\big|_{\mathfrak g^x}.
\]
After shrinking $T_0$, the operator $A_zA_1^{-1}$
preserves each of the lattices $\mathcal{L}^{x, -}$,
$\mathcal L^{x,2}$ and $\mathcal L_Y\cap\mathfrak g^x$.
In particular,
$$
 A_z^{-1}\mathcal{L}^x=A_1^{-1}\mathcal{L}^x
 \ z\in T_0.
$$

Here we have also shrunk $T_0$ so that the relative
discriminant is constant on $xT_0$.
The local character expansion at $x$ holds on a common
neighbourhood for all $xz$, $z\in T_0$. Indeed, choose a
sufficiently small lattice $B\subset\mathfrak g_x$
on which the expansion at $x$ holds, and shrink $T_0$
so that $\log(T_0)\subset B$. Since $\log(z)$ is central
in $\mathfrak{g}_x$, we have
$$
 \Theta_\pi(xz\exp X)
 =\Theta_\pi(x\exp(\log(z)+X)),
 \ X\in B\ \text{regular semisimple}.
$$
Moreover, nilpotent orbital Fourier transforms are invariant
under translation by $\log(z)$. Thus the expansion has the same
coefficients for every $z\in T_0$.

We will now use semisimple descent to compute the integral for $xz$,
$z\in T_0$. To simplify notation, we write $x$ for $xz$ in the
following calculation. We normalise the measures so that the summands
of $\mathcal L$ have volume one and use compatible measures under
the exponential map.
For sufficiently large $b$, the map
$$\varpi_F^b\mathcal{L}^x\times \varpi_F^b\mathcal{L}_x\rightarrow G:
(Z, X)\mapsto {\rm exp}(-x^{-1}Zx){\rm exp}(X){\rm exp}(Z)$$
is a local $F$-analytic isomorphism. Its differential at zero is $(Z,X)\mapsto A_z Z+X$. Thus, for large $n$, it maps $\varpi_F^n A_z^{-1}\mathcal L^x\times\varpi_F^n\mathcal L_x$ bijectively onto $G_n$, with absolute Jacobian $D^G(x)$. Here $n$ can be chosen independently of $z$, by compactness and the equality $A_z^{-1}\mathcal L^x=A_1^{-1}\mathcal L^x$. Thus, we get
\begin{equation}\label{bch_expansion}
 \begin{aligned}
 &\int_{G_n}\Theta_\pi(x\gamma)\xi_n(\gamma)^{-1}d\gamma\\
 &\quad=D^G(x)\int_{\varpi_F^n A_z^{-1}\mathcal L^x}
 \int_{\varpi_F^n\mathcal L_x}\Theta_\pi(x{\rm exp}(X))\\
 &\ \times
 \xi_n({\rm exp}(-x^{-1}Zx){\rm exp}(X){\rm exp}(Z))^{-1}dX\,dZ.
 \end{aligned}
\end{equation}
 In the expansion
 \eqref{bch_expansion},
 the terms occurring in the
 Campbell--Hausdorff formula
 of degree at least three have valuation
greater than or equal to  $3n-c$, for a constant $c$ independent of $z$.
After scaling with $\varpi_F^{-2n}$, these terms
 lie in the conductor of $\psi_0$, for all sufficiently
large $n$ independently of $z$.
The mixed terms in $Z$ and $X$ vanish under $B_Y$, and the quadratic
term in $Z$ gives $\frac12 B_Y(Z,x^{-1}Zx-Z)$. Thus, dividing by
$\mathrm{vol}(G_n)$ and scaling $Z$ by $\varpi_F^n$, we get that
$F_n(x)$ is equal to the product of the integrals
  $$
    D^G(x)\dfrac{1}{{\rm vol}(\mathcal{L}^x)}\int_{(1-{\rm Ad}
    (x^{-1}))^{-1}\mathcal{L}^x}
    \psi_0(-\tfrac12 B_Y(Z, x^{-1}Zx-Z))dZ$$
    and
    $$
    \dfrac{1}{{\rm vol}
    (\varpi_F^n\mathcal{L}_x)}\int_{\varpi_F^n\mathcal{L}_x}
    \xi_{n}({\rm exp}(X))^{-1}\Theta_\pi(x{\rm exp}(X))dX.
$$
Since $\mathcal{O}_{\rm reg}$ is the highest
nilpotent orbit in the centralizer of $x$, we get that
(see \cite[Lemma I.12]{degenerate_models})
$$\dfrac{1}{{\rm vol}
(\varpi_F^n\mathcal{L}_x)}\int_{\varpi_F^n\mathcal{L}_x}
    \xi_{n}({\rm exp}(X))^{-1}\Theta_\pi(x{\rm exp}(X))dX=c_{\pi,
    \mathcal{O}_{{\rm reg}}}(x).$$
So we are now reduced to showing
that
\begin{equation}\label{FT_L^x}
D^G(x)\dfrac{1}{{\rm vol}(\mathcal{L}^x)}\int_{(1-{\rm Ad}
(x^{-1}))^{-1}\mathcal{L}^x}
    \psi_0(-\tfrac12 B_Y(Z, x^{-1}Zx-Z))dZ=D^{G/M}(x)^{1/2}.\end{equation}
    We set
$$
 Z=\begin{pmatrix}C&0\\D&C\end{pmatrix}+U+W,\
 U=\begin{pmatrix}A&0\\0&0\end{pmatrix}\in\mathcal W^{x,-},\
  W=\begin{pmatrix}0&B\\0&0\end{pmatrix}\in\mathcal W^{x,2}.
$$
We have
$$B_Y(Z,x^{-1}Zx-Z)=2B_Y(U,x^{-1}Wx-W)+B_Y(U-x^{-1}Ux,W-
x^{-1}Wx).
$$
Note that $\mathcal{L}^{x, -}$ and $\mathcal{L}^{x, 2}$ are
dual lattices with respect to the pairing $\psi_0\circ B_Y$.
Since $p\neq2$, the second term divided by $2$ lies in the
conductor of $\psi_0$ on the domain of integration.
Thus, we have
\begin{align*}
 &\int_{(1-{\rm Ad}(x^{-1}))^{-1}\mathcal{L}^x}
   \psi_0\bigl(-\tfrac12 B_Y(Z,x^{-1}Zx-Z)\bigr)\,dZ\\
 &=\left|\det(1-{\rm Ad}(x);
                  \mathfrak{g}_Y\cap\mathfrak{g}^x)\right|_F^{-1}\\
 &\quad\times
 \int_{(1-{\rm Ad}(x^{-1}))^{-1}\mathcal{L}^{x,-}}
 \int_{(1-{\rm Ad}(x^{-1}))^{-1}\mathcal{L}^{x,2}}
 \psi_0\bigl(-B_Y(U,x^{-1}Wx-W)\bigr)\,dW\,dU.
\end{align*}
We set $W'=x^{-1}Wx-W$. Then, the above double integral, denoted by $I(x)$,
is equal to
$$I(x)=
|{\rm det}(1-{\rm Ad}(x);\mathcal W^{x, 2})|_F^{-1}\int_{(1-{\rm Ad}(x^{-1}))^{-1}\mathcal{L}^{x,-}}
 \int_{\mathcal{L}^{x,2}}
 \psi_0\bigl(-B_Y(U, W')\bigr)\,dW'\,dU.$$
 By duality of the chosen lattices, we get that the integral in \eqref{FT_L^x}
 is
 $$\dfrac{D^G(x)}
 {|{\rm det}(1-{\rm Ad}(x);(\mathfrak{g}_Y^x\oplus
 \mathcal W^{x, 2}))|_F}=
 |{\rm det}(1-{\rm Ad}(x); \mathcal W^{x,-})|_F.$$
But $\mathcal W^{x, -}$ is in duality with $\mathcal W^{x, 2}=\mathfrak{g}^x\cap \mathfrak{n}$.
Since $\mathfrak{n}$ and $\overline{\mathfrak{n}}$ are in duality, we get that
$$|{\rm det}(1-{\rm Ad}(x); \mathcal W^{x,-})|_F=
|{\rm det}(1-{\rm Ad}(x); \mathfrak{g}^x\cap
(\mathfrak{n}\oplus \overline{\mathfrak{n}}))|_F^{1/2}=D^{G/M}(x)^{1/2}.$$
Thus, we get that $$F_n(x)=D^{G/M}(x)^{1/2}
c_{\pi, \mathcal{O}_{\rm reg}}(x).$$
Returning to our original notation, we have shown the above equality uniformly for $xz$, $z\in T_0$.
It follows that there exists $n_0$ such that
$$
 F_n(xz)
 =D^{G/M}(xz)^{1/2}c_{\pi,\mathcal{O}_{\rm reg}}(xz)
 =D^{G/M}(x)^{1/2}c_{\pi,\mathcal{O}_{\rm reg}}(x)
 \ (z\in T_0,\ n\geq n_0).
$$
Choose $K$ as above with $xK$ contained in the image of $K_0\times T_0$.
Choose $K$ also so that $\Theta_{\pi_{N,\psi}}$ is constant
on $xK$, and then take $n\geq\max\{n_0,m_K\}$.
Using \eqref{averaged_character}, we obtain
$$
 \Theta_{\pi_{N,\psi}}(x)
 =\frac1{{\rm vol}(K)}\int_K F_n(xk)\,dk
 =D^{G/M}(x)^{1/2}c_{\pi,\mathcal O_{\rm reg}}(x).
$$
This proves the proposition.
\end{proof}
\begin{lemma}
    Note that $D^{G/M}(x')$ is equal to $D^{G_D/M_D}(x)$,
    for two elliptic regular semisimple elements $x$ and $x'$ of $D^\times$
    and ${\rm GL}_3(F)$ which have the same characteristic polynomial.
\end{lemma}
\begin{proof}
Over a splitting field, the two elements are conjugate under the
identification of the groups and their Levi subgroups. Thus the
determinants defining the relative discriminants are equal.
\end{proof}
\begin{theorem}
Let $\delta$ be a cuspidal representation obtained as
the Jacquet--Langlands transfer of an irreducible smooth representation
$\tau$ of $D^\times$.
    The $D^\times$
    representation ${\rm Sp}(\tau)_{N_D, \psi_D}$ is irreducible
    and its Jacquet--Langlands transfer is the cuspidal representation
    $u(\delta, 2)_{N, \psi}$.
    \end{theorem}
    \begin{proof}
    If we set $\pi_D={\rm Sp}(\tau)$ and $\pi=u(\delta,2)$, then
    the Jacquet--Langlands transfer of $\pi_D$ is $\pi$. Thus, we get that
    $\Theta_\pi(x'\exp X)=\Theta_{\pi_D}(x\exp X)$ for matching $x$
    and $x'$ as above and sufficiently small regular semisimple $X$ in the common
    Lie algebra $\mathfrak{gl}_2(E)$, since these perturbed elements
    are matching regular semisimple elements. Using the germ
    expansions \eqref{germ_semisimple_elliptic_D},
    \eqref{germ_semisimple_elliptic_F}, and the linear independence
    of Fourier transforms of nilpotent orbital integrals, we get that
    $$c_{\pi_D, \mathcal{O}_{\rm reg}}(x)=c_{\pi,\mathcal{O}_{\rm reg}}(x').$$
    Using the above lemma, \eqref{germ_non_split} and \eqref{germ_split}, we get that
    $$\Theta_{u(\delta, 2)_{N, \psi}}(x')=
    \Theta_{{\rm Sp}(\tau)_{N_D, \psi_D}}(x).$$
    By Proposition \ref{speh_mirabolic_irr}, $u(\delta,2)_{N,\psi}$
    is irreducible and cuspidal. Thus the character of its inverse
    Jacquet--Langlands transfer agrees with that of
    ${ \rm Sp}(\tau)_{N_D,\psi_D}$ off the centre, and hence everywhere
    by local constancy. The result follows.
    \end{proof}
    \begin{corollary}
        Assume also that $p\neq 3$. The ${\rm GL}_3(F)$ representation $u(\delta, 2)_{N, \psi}$ is isomorphic
        to $(\omega_\delta\circ {\rm det})\otimes\delta^\vee$.
    \end{corollary}
    \begin{proof}
    By Theorem \ref{thm: main-theorem-d-is-3} and the above theorem,
    the multiplicity $m$ is one. The result follows since the
    Jacquet--Langlands correspondence commutes with twists and
    contragredients and preserves central characters.
    \end{proof}

        \section{Speh representations and Tate cohomology}
\label{section_tate_cohomology}
Treumann and Venkatesh in \cite{tv_annals} introduced
Tate cohomology into the theory of $p$-adic groups to establish
some cases of modular Langlands functoriality between
mod-$\ell$ representations of $G(F)$ and $G^\sigma(F)$,
where $G$ is a reductive algebraic group defined over $F$ and
$\sigma$ is an $F$-automorphism of $G$ of prime order $\ell$.
In this section, we use Tate cohomology to bound the multiplicity
$m$ in Theorem~\ref{thm: main-theorem-d-is-3} using the results on
twisted Jacquet modules of Speh representations proved in the split case.

\subsection{}\label{tate_notation}
Let $\ell$ be a prime number distinct from $p$.
Let $\Lambda$ be a discrete valuation ring of characteristic zero
with maximal ideal $\ell\Lambda$, and set $k=\Lambda/\ell\Lambda$.
Let $\mathcal K$ be the field of fractions of $\Lambda$.
Let $H$ be a group and let $\Gamma\subset{\rm Aut}(H)$
be a cyclic group of order $\ell$. Fix a generator $\sigma$ of
$\Gamma$. Let $H^\sigma$ be the subgroup of $H$ fixed by $\sigma$.
Let $M$ be a $\Lambda[H\rtimes\Gamma]$-module and put
$N_\sigma=1+\sigma+\cdots+\sigma^{\ell-1}$. The Tate cohomology
groups $\widehat H^i(\Gamma,M)$ are defined as the cohomology
groups of the complex
$$\cdots \longrightarrow M_{-2}\xrightarrow{1-\sigma}M_{-1}
\xrightarrow{N_\sigma}M_0\xrightarrow{1-\sigma}M_1
\xrightarrow{N_\sigma}M_2\longrightarrow\cdots,$$
where $M_i=M$ for all $i\in\mathbb Z$. In particular,
\[
 \widehat H^0(\Gamma,M)=M^\Gamma/N_\sigma M,\ 
 \widehat H^1(\Gamma,M)=\ker(N_\sigma)/(1-\sigma)M.
\]
Since $\ell$ annihilates these groups, the spaces
$\widehat H^i(\Gamma,M)$ are $k$-representations of $H^\sigma$.
We have
$$\widehat H^{i+2}(\Gamma,M)\simeq\widehat H^i(\Gamma,M),
\quad i\in\mathbb Z.$$
In the rest of the section, we take $\ell=3$ and assume that the residual
characteristic of $F$ is not equal to $3$. We take
$\mathcal K=\mathbb Q_3^{\rm un}$, the maximal unramified extension
of $\mathbb Q_3$ in $\overline{\mathbb Q}_3$, and $\Lambda$ to be
its ring of integers. Thus $k=\overline{\mathbb F}_3$.
Let ${\rm Fr}:k\rightarrow k$ be the Frobenius automorphism
$x\mapsto x^3$. For any $k$-representation $V$, we denote by
$V^{(3)}$ its Frobenius twist $V\otimes_{k,{\rm Fr}}k$, where the
group acts on the first factor.
For any smooth integral $\mathcal K$-representation $(\pi,V)$,
we denote by $r_3(\pi)$ its mod-$3$ reduction. We use the same
notation $r_3(\mathcal{L})$ for $\mathcal{L}/3\mathcal{L}$,
for any $\Lambda$-lattice $\mathcal{L}$.

\subsection{}\label{tate_ramified_pair}
Fix an additive character $\psi_0$ of $F$ with values in
$\Lambda^\times$, trivial on $\mathfrak p_F$ and non-trivial on
$\mathfrak o_F$. Let $D$ be the cubic division algebra fixed in
Section~\ref{notations}, and let $E$ be the unramified extension
of $F$ of degree $3$. Put $\psi_E=\psi_0\circ{\rm Tr}_{E/F}$ and
$D_E=D\otimes_F E$. Let $H$ be the algebraic group
${\rm GL}_1(D)$.
Note that $H(F)=D^\times$ and $H(E)=D_E^\times$ is isomorphic to
${\rm GL}_3(E)$. The group $\Gamma={\rm Gal}(E/F)$ acts naturally
on $H(E)$ such that $H(E)^\Gamma=H(F)$.
We fix a generator $\sigma$ of $\Gamma$. For a local field $K$
we put $U_K=\mathfrak o_K^\times$ and $U_K^i=1+\mathfrak p_K^i$
for $i\geq1$, and use similar notation for $D$. We write $v_K$
for the normalised valuation on $K$ and $k_K$ for its residue field.
We choose the square roots used in normalised induction so that
$q_E^{1/2}=(q_F^{1/2})^3$, where $q_E=|k_E|$.

\subsubsection{}\label{tate_ramified_tau}
Let $(L,\theta)$ be a $\Lambda$-valued admissible pair
consisting of a totally ramified cubic extension $L/F$ and a
smooth admissible character $\theta:L^\times\rightarrow\Lambda^\times$.
We consider $L$ as a subfield of $D$. We set $L_E=L\otimes_F E$,
which we identify with a subfield of $D_E$. We set $\theta_E$
to be the character $\theta\circ{\rm Nr}_{L_E/L}$.
Let $\theta_0:L^\times\rightarrow\Lambda^\times$ be a character
of minimal level among the twists
$$\{\,\theta\cdot (\chi^{-1}\circ{\rm Nr}_{L/F}):
\chi:F^\times\rightarrow\Lambda^\times\ \text{a smooth character}\,\}.$$
Fix $\chi$ such that $\theta=\theta_0(\chi\circ{\rm Nr}_{L/F})$.
Let $m$ be the least non-negative integer such that $\theta_0$
is trivial on $U_L^{m+1}$. We assume that $m>0$. We have
$$\theta_0(1+x)=\psi_0({\rm Tr}_{L/F}(\beta x)),\quad
 x\in\mathfrak p_L^{\lfloor m/2\rfloor+1},$$
for some $\beta\in L$ with $v_L(\beta)=-m$. By minimality,
$3\nmid m$ and $L=F[\beta]$. Thus,
$[\mathfrak o_D,m,0,\beta]$ is a simple stratum in $D$
associated with the pair $(L,\theta_0)$.
We define
$$a=\lfloor m/2\rfloor+1,\ \ b=\lfloor(m+1)/2\rfloor.$$
Let $H_F^1$ be the group $U_L^1U_D^{a}$.
We extend $\theta_0|_{U_L^1}$ to a character $\vartheta_F$
of $H_F^1$ by setting
$$\vartheta_F(1+x)=\psi_\beta(1+x)=\psi_0({\rm Tr}_{D/F}(\beta x)),
\quad x\in\mathfrak p_D^{a}.$$
There exists a unique irreducible representation $\eta_{\theta_0}$
of $J_F^1=U_L^1U_D^{b}$ containing $\vartheta_F$.
Let $J_F$ be the group $\mathfrak o_L^\times U_D^{b}$, and
observe that $J_F=\mathfrak o_F^\times J_F^1$.
The representation $\eta_{\theta_0}$ extends
to $F^\times J_F$ by letting $F^\times$ act via
$\theta_0|_{F^\times}$. We set $\widetilde J_F=L^\times U_D^{b}$,
and note that $\widetilde J_F/F^\times J_F\simeq\mathbb Z/3\mathbb Z$
is generated by the image of a uniformiser of $L$.

We claim that $\eta_{\theta_0}$ extends (uniquely)
to a $\mathcal K$-representation of $\widetilde J_F$.
The first author learned it from Sean Cotner.
We choose a uniformiser $\varpi_L$ such that $\varpi_L^3\in F^\times$.
 Indeed, conjugation by $\varpi_L$
preserves $\vartheta_F$ and hence the isomorphism class of
$\eta_{\theta_0}$. If $A$ is a corresponding intertwining operator,
then $A^3=c\,{\rm id}$ for some $c\in\mathcal K^\times$. Taking
determinants, we get $c^{\dim\eta_{\theta_0}}=(\det A)^3$.
Since $\dim\eta_{\theta_0}$ is a power of $p$, $c$ is a cube in
$\mathcal K^\times$. Thus we may normalise $A$ so that
$A^3=\theta_0(\varpi_L^3)\,{\rm id}$. This normalisation is unique
since $\mathcal K$ contains no non-trivial cube root of unity.
We denote this extension by $\Lambda_{\theta_0}$.
The representation $\tau_\theta$ defined by setting
\begin{equation}
 \tau_\theta=(\chi\circ{\rm Nr}_{D/F})\otimes
 \bigl({\rm ind}_{\widetilde J_F}^{D^\times}\Lambda_{\theta_0}\bigr)
\end{equation}
is an irreducible smooth representation of $D^\times$.
We denote by $\Lambda_F$ the $\widetilde J_F$-representation
$\Lambda_{\theta_0}\otimes(\chi\circ{\rm Nr}_{D/F})$,
and for simplicity set $\tau=\tau_\theta$. The mod-$3$ reduction of $\tau$
is irreducible.

\subsubsection{}\label{tate_ramified_tau_E}
Note that the pair $(L_E,\theta_E)$ is an admissible pair for $E$.
Put $\theta_{0,E}=\theta_0\circ{\rm Nr}_{L_E/L}$ and
$\chi_E=\chi\circ{\rm Nr}_{E/F}$. Then $\theta_{0,E}$ is of
minimal level among the twists
$\theta_E(\chi'\circ{\rm Nr}_{L_E/E})^{-1}$, where $\chi'$ runs
over the smooth $\Lambda^\times$-valued characters of $E^\times$.
The level of $\theta_0\circ{\rm Nr}_{L_E/L}$ is $m$ and the
associated simple stratum in $D_E\simeq M_3(E)$ is
$[\mathfrak A_E,m,0,\beta_E]$, where
$\mathfrak A_E=\mathfrak o_D\otimes_{\mathfrak o_F}\mathfrak o_E$
and $\beta_E=\beta\otimes1$.
Write $\mathfrak P_E=\mathfrak p_D\otimes_{\mathfrak o_F}\mathfrak o_E$
and $U_{\mathfrak A_E}^i=1+\mathfrak P_E^i$ for $i\geq1$.
Let $(\widetilde J_E,\Lambda_E)$ be the extended simple type
constructed from $(L_E,\theta_E)$ as in the case of $D^\times$,
using $\psi_E$ in place of $\psi_0$. Thus
\[
 H_E^1=U_{L_E}^1U_{\mathfrak A_E}^a,\quad
 J_E^1=U_{L_E}^1U_{\mathfrak A_E}^b,\quad
 J_E=U_{L_E}J_E^1,\quad \widetilde J_E=L_E^\times J_E^1.
\]
Let $\tau_{\theta_E}$ be the irreducible representation
$\ind_{\widetilde J_E}^{D_E^\times}\Lambda_E$.
We also write $\tau_E=\tau_{\theta_E}$.
Note that the subgroups $\widetilde J_E$, $J_E$, $J_E^1$ and $H_E^1$
are stable under the action of $\Gamma$ on $D_E$. We also note
that $\Lambda_E^\sigma\simeq\Lambda_E$, since $\theta_E$ is
$\Gamma$-invariant. By the same determinant argument as above,
$\Lambda_E$ extends uniquely over $\mathcal K$ to
$\widetilde J_E\rtimes\Gamma$.
\subsubsection{}\label{tate_ramified_lattice}
Let $\mathcal L$ be the induced lattice
$\ind_{\widetilde J_E}^{{\rm GL}_3(E)}\Lambda_E^0$, where
$\Lambda_E^0$ is a $\Lambda[\widetilde J_E\rtimes\Gamma]$-lattice
in $\Lambda_E$.
The mod-$3$ reduction of $\tau_E$ is irreducible.
\begin{lemma}\label{tate_ramified_type}
 With the above notation, we have
 $\widehat H^0(\Gamma,\mathcal L)\simeq r_3(\tau_\theta)^{(3)}$
 and $\widehat H^1(\Gamma,\mathcal L)=\{0\}$.
\end{lemma}
\begin{proof}
Since $J_E^1$ is a pro-$p$ group and
$\widetilde J_E/J_E^1\simeq\langle\varpi_L\rangle\times k_{L_E}^\times$,
we get that $H^1(\Gamma,\widetilde J_E)=1$ by Hilbert's Theorem~90
for finite fields. Thus
$(D_E^\times/\widetilde J_E)^\Gamma=D^\times/\widetilde J_F$.
By the restriction lemma of Treumann and Venkatesh
\cite[Section~3.3]{tv_annals}, it is enough to show that
$$\widehat H^0(\Gamma,\Lambda_E^0)
\simeq r_3(\Lambda_F)^{(3)},\ 
\widehat H^1(\Gamma,\Lambda_E^0)=\{0\}.$$
The above equalities follow when $m$ is odd, since $\Lambda_E^0$
has rank one, $\Gamma$ acts trivially on it and the restriction of
$\Lambda_E$ to $\widetilde J_F$ is $\Lambda_F^3$.

Consider the case where $m$ is even. Note that
 $3\nmid m$, and we have $[J_F^1:H_F^1]=q_F^2$ and
$[J_E^1:H_E^1]=q_E^2=q_F^6$. Thus $\dim\eta_{\theta_0}=q_F$ and
${\rm rank}_\Lambda \Lambda_E^0=q_E=q_F^3$. We first note that
$${\rm End}_\Lambda(\Lambda_E^0)\simeq{\rm ind}_{H_E^1}^{J_E^1}{\bf1}
\quad\text{as }J_E^1\text{-representations},$$
where $J_E^1$ acts by conjugation on the left hand side.
Indeed, the operators $\Lambda_E(j)$, for $j$ running over a set of
representatives of $J_E^1/H_E^1$, span distinct character spaces
by the non-degeneracy of the commutator pairing. This remains true
modulo $3$, since $p\neq3$. Hence these operators form a basis of
${\rm End}_\Lambda(\Lambda_E^0)$.
The group $\Gamma$ permutes the corresponding
lines and thus the above isomorphism is $\Gamma$-equivariant.
Say  $a_i=\dim_k\widehat H^i(\Gamma, \Lambda_E^0)$ for $i=0,1$.
Applying the K\"unneth formula for Tate cohomology
\cite[Corollary~2.2]{MR1620091} to $\Lambda_E^0\otimes_\Lambda
(\Lambda_E^0)^\vee$, we get
$$
 a_0^2+a_1^2=q_F^2,\  2a_0a_1=0.
$$
The congruence
$$a_0-a_1\equiv{\rm rank}_\Lambda\Lambda_E^0=q_F^3\equiv q_F\pmod{3}$$
now gives $a_0=q_F$ and $a_1=0$.
From the uniqueness of the Heisenberg representation and the
dimension just computed, we get that
\begin{equation}\label{lemma_h^0_equality}
 \widehat H^0(\Gamma,\Lambda_E^0)\simeq r_3(\Lambda_F)^{(3)}
\end{equation}
as $J_F^1$-representations. Using the action of the centre $E^\times$
on $\Lambda_E^0$, we get that the isomorphism
\eqref{lemma_h^0_equality} is $F^\times J_F^1$-equivariant.
Since $\widetilde J_F/F^\times J_F^1$ is isomorphic to
$\mathbb Z/3\mathbb Z$ and $k^\times$ has no element of order $3$,
the action on the one-dimensional space of $J_F^1$-intertwiners is
trivial. Thus \eqref{lemma_h^0_equality} is also
$\widetilde J_F$-equivariant. This proves the lemma.
\end{proof}

\subsection{}\label{tate_unramified_pair}
We now consider the case where $\tau$ is constructed from an
unramified admissible pair $(E,\theta)$. We fix an embedding
$E\hookrightarrow D$ and take $\theta:E^\times\to\Lambda^\times$.
Let $\theta_0$ be a character of minimal level in the set
$$\{\,\theta(\chi^{-1}\circ{\rm Nr}_{E/F}):
\chi:F^\times\rightarrow\Lambda^\times\ \text{a smooth character}\,\}.$$
Write $\theta=\theta_0(\chi\circ{\rm Nr}_{E/F})$. Let $m$ be the
level of $\theta_0$ and assume that $m>0$. We have
$$\theta_0(1+x)=\psi_0({\rm Tr}_{E/F}(\beta x)),\quad
x\in\mathfrak p_E^{\lfloor m/2\rfloor+1},$$
for some $\beta\in E$ with $v_E(\beta)=-m$. By minimality, the
image of $\varpi_F^m\beta$ in $k_E$ does not belong to $k_F$.
Given $\beta$, we have compact open subgroups
$$H_F^1=U_E^1U_D^{\lfloor3m/2\rfloor+1},\ 
J_F^1=U_E^1U_D^{\lfloor(3m+1)/2\rfloor}.$$
In this case, even when $m$ is even, we get that $H_F^1$ is equal
to $J_F^1$. Indeed, for $m$ even we have
$U_D^{3m/2}=U_E^{m/2}U_D^{3m/2+1}$. Put $m^\ast=\lfloor3m/2\rfloor+1$,
$J_F=U_EU_D^{m^\ast}$ and $\widetilde J_F=E^\times U_D^{m^\ast}$.
Thus, we have
$$\tau\simeq\ind_{\widetilde J_F}^{D^\times}\Lambda_F,$$
where $\Lambda_F$ is defined by setting
$$\Lambda_F(eu)=\theta(e)\chi({\rm Nr}_{D/F}(u))
\psi_0({\rm Tr}_{D/F}(\beta(u-1))),\quad e\in E^\times,\quad u\in U_D^{m^\ast}.$$
As in the totally ramified case, $r_3(\tau)$ is irreducible.

\subsubsection{}\label{tate_unramified_tau_E}
We now construct an integral $\mathcal K$-representation
$\tau_E$ of ${\rm GL}_3(E)$ such that, for any
$\Lambda[{\rm GL}_3(E)\rtimes\Gamma]$-lattice $\mathcal L$ in
$\tau_E$, the space $\widehat H^0(\Gamma,\mathcal L)$ is isomorphic
to $r_3(\tau)^{(3)}$ and $\widehat H^1(\Gamma,\mathcal L)$ is trivial.
Since $p\neq 3$, twisting if necessary, we may assume that $\theta=\theta_0$.
Let $U_{\mathfrak A}$ be the group of units in the order
$\mathfrak A=\mathfrak o_D\otimes_{\mathfrak o_F}\mathfrak o_E$
and set
$$U_{\mathfrak A}^i=1+\mathfrak p_D^i\otimes_{\mathfrak o_F}\mathfrak o_E,
\quad i>0.$$
Note that $U_{\mathfrak A}=U_{\mathfrak A}^0$ is a $\Gamma$-stable
Iwahori subgroup of ${\rm GL}_3(E)$ and $U_{\mathfrak A}^i$ gives
its standard filtration. We observe that
$$(U_{\mathfrak A}^i)^\Gamma=U_D^i,\quad i\geq0,$$
where $U_D^0=U_D$.
Let $T=(E\otimes_F E)^\times$ and choose a Borel subgroup $B$ of
${\rm GL}_3(E)$ containing $T$ such that
$$U_{\mathfrak A}=(U_{\mathfrak A}\cap N)
(T\cap U_{\mathfrak A})(N^-\cap U_{\mathfrak A}),$$
where $N$ and $N^-$ are the unipotent radicals of $B$ and of its
opposite with respect to $T$, respectively. We fix an identification
of $T$ with $(E^\times)^3$ under which $e\otimes1$ corresponds to
$(e,\sigma(e),\sigma^2(e))$, and set
$$\eta=\theta\otimes\theta^\sigma\otimes\theta^{\sigma^2},\ 
\theta^\sigma=\theta\circ\sigma^{-1}.$$
We take
$$\tau_E= i_{B(E)}^{{\rm GL}_3(E)}\eta,$$
where the induction is normalised. The three characters are
distinct on $U_E^1$, even after reduction modulo $3$. In particular,
$\tau_E$ and its mod-$3$ reduction are irreducible. Note that
$\tau_E$ is a $\Gamma$-stable representation.
\subsubsection{}\label{tate_iwahori}
Let $\mathcal L$ be a $\Lambda[{\rm GL}_3(E)\rtimes\Gamma]$-lattice
in $\tau_E$. Note that the reduced building of $D^\times$ is a single
point corresponding to the chamber of the Iwahori subgroup $U_{\mathfrak{A}}$.
Using the Schneider--Stuhler resolution \cite[Theorem~II.3.1]{MR1471867}, we get that
$$\widehat H^i(\Gamma,\mathcal L)\simeq
\widehat H^i(\Gamma,\mathcal L^{U_{\mathfrak A}^{3m+1}}).$$

Let $J_E$ be the group $T(\mathfrak o_E)U_{\mathfrak A}^{m^\ast}$.
Note that the character $\eta$ of $T(\mathfrak o_E)$ extends
to a character of $J_E$ such that $J_E\cap N$ and $J_E\cap N^-$
are both contained in the kernel of this extension.
We denote the corresponding extension of the permuted character
by $\eta^w$, for $w\in S_3$. Moreover, as $U_{\mathfrak A}$-representations,
we have
$$\mathcal L^{U_{\mathfrak A}^{3m+1}}\simeq
\bigoplus_{w\in S_3}\ind_{J_E}^{U_{\mathfrak A}}\eta^w.$$
The above isomorphism follows by Mackey theory since
$J_E$ is the stabiliser in $U_{\mathfrak A}$ of
$\eta^w|_{U_{\mathfrak A}^{m^\ast}}$. The action of $\sigma$ on $S_3$
is by conjugation by a $3$-cycle and a uniformiser $\varpi_D$
normalising $E$ permutes the three fixed summands cyclically.
Note that $D^\times=\langle\varpi_D\rangle U_D$, and
 $\varpi_D^3\in \widetilde{J}_F$. Thus, as $D^\times$-representations, we have
$$\widehat H^0(\Gamma,\mathcal L)\simeq
{\rm ind}_{\widetilde J_F}^{D^\times}(\overline{\Lambda}_F)^3
\simeq r_3(\tau)^{(3)},\ 
\widehat H^1(\Gamma,\mathcal L)=\{0\}.$$

\subsection{}\label{tate_speh}
Let $\nu_E=|\det|_E$ on ${\rm GL}_r(E)$. We write
$\overline\nu_E$ and $\overline\nu_D$ for the reductions of the
corresponding characters. We denote by $r_{P(E)}$ and $r_{P_D}$
the normalised Jacquet functors for the parabolic subgroups of type
$(3,3)$ and $(1,1)$, respectively. In this subsection $N(E)$
denotes the unipotent radical of $P(E)$.

\subsubsection{}\label{tate_speh_representation}
When $\tau$ is induced from $(L,\theta)$, where $L$ is totally
ramified, we denote by $\Pi_E=Z(\Delta_E)$ the
Zelevinsky representation associated with the segment
$$[\tau_E\nu_E^{-1/2},\tau_E\nu_E^{1/2}].$$
Note that the reduction of $Z(\Delta_E)$ modulo $3$ is irreducible.
Thus, up to homothety, there is a unique stable lattice in
$Z(\Delta_E)$.
The mod-$3$ reduction of ${\rm Sp}(\tau_\theta)$ is irreducible, and
it is the Speh representation of ${\rm GL}_2(D)$ associated with
$r_3(\tau_\theta)$. For both assertions we use
\cite[Proposition~1.10]{MR3639599} in the case
where the cuspidal representation has irreducible reduction.

When $\tau$ is constructed from the admissible pair $(E,\theta)$,
we set
$$\Pi_E=(\theta\circ{\rm det}_2)\times
(\theta^\sigma\circ{\rm det}_2)\times
(\theta^{\sigma^2}\circ{\rm det}_2),$$
where each $\theta^{\sigma^i}\circ{\rm det}_2$ is a character of
${\rm GL}_2(E)$. The three characters $\theta^{\sigma^i}$ have
distinct restrictions to $U_E^1$ after reduction mod-$3$.
Hence, the three
segments are on distinct cuspidal lines and the induced
representation remains irreducible even after mod-$3$ reduction
\cite[Corollary~7.32]{MR3178433}.

\subsubsection{}\label{tate_speh_action}
We first extend the representation $\Pi_E$ to
${\rm GL}_6(E)\rtimes{\rm Gal}(E/F)$ for the entrywise action
of a generator $\sigma_0$ of ${\rm Gal}(E/F)$. Let $V$ be the group
$$\left\{v(X,Y,Z)=
\begin{pmatrix}I_2&X&Y\\0&I_2&Z\\0&0&I_2\end{pmatrix}:
 X,Y,Z\in{\rm M}_{2\times2}(E)\right\},$$
and let $\psi_V(v(X,Y,Z))=\psi_E({\rm tr}(X+Z))$.
Note that the pair $(V,\psi_V)$ corresponds to the partition
$(3,3)$ and gives the highest Whittaker model of $\Pi_E$.
In particular,
\begin{equation}\label{mul_one_h_whit}
 {\rm dim}({\rm Hom}_V(\Pi_E,\psi_V))=1.
\end{equation}
Let $W(\Pi_E,\psi_V)$ be the image of $\Pi_E$ in
${\rm Ind}_V^{{\rm GL}_6(E)}\psi_V$. Let
$f^{\sigma_0}(g)=f(\sigma_0^{-1}(g))$.
Since $\Pi_E^{\sigma_0}\simeq\Pi_E$ and $\psi_V$ is fixed by
$\sigma_0$, uniqueness in \eqref{mul_one_h_whit} implies that
$f^{\sigma_0}\in W(\Pi_E,\psi_V)$ for all $f\in W(\Pi_E,\psi_V)$.
We extend the representation $\Pi_E$ to the group
${\rm GL}_6(E)\rtimes{\rm Gal}(E/F)$ by setting
$$T_{\sigma_0}(f)=f^{\sigma_0},\quad f\in W(\Pi_E,\psi_V).$$
Now, the representation $\Pi_E$ extends to the group
${\rm GL}_6(E)\rtimes\Gamma$ as follows. Write
$\sigma={\rm Int}(b)\circ\sigma_0$ on $D_E^\times$ and
we get that
$b\sigma_0(b)\sigma_0^2(b)=cI_3$. We set
$b_2={\rm diag}(b,b)$.
The central character of $\Pi_E$ restricts to $\omega_\tau^6$ on
$F^\times$ in both cases. Hence
\[
 T_\sigma=\omega_\tau(c)^{-2}\Pi_E(b_2)T_{\sigma_0}
 \ \text{satisfies}\  T_\sigma^3=1.
\]
Let $\mathcal L$ be a $\Lambda[{\rm GL}_6(E)]$-stable
lattice in $\Pi_E$. We may take the sum of the three translates
of a stable lattice under $T_\sigma$. By irreducibility of the
reduction, this lattice is unique up to homothety.

\subsubsection{}\label{tate_jacquet}
For $X\in M_3(E)$, put $\Psi(n(X))=\psi_E({\rm tr}(X))$.
The character $\Psi$ is $\Gamma$-invariant and
$\Psi|_{N_D}=\psi_D^3$. For $\xi=1$ or $\Psi$ and for any smooth
$\Lambda[{\rm GL}_6(E)\rtimes\Gamma]$-module $M$, the natural map
\begin{equation}\label{tate_coinvariants}
 \widehat H^i(\Gamma,M)_{N_D,\overline\xi|_{N_D}}
 \longrightarrow\widehat H^i(\Gamma,M_{N(E),\xi})
\end{equation}
is an isomorphism. Here we take unnormalised coinvariants and
$\overline\xi$ denotes the reduction mod-$3$ of $\xi$.
The injectivity of \eqref{tate_coinvariants} was proved in
\cite[Theorem~3.4.2]{MR5149843}. Surjectivity follows from similar arguments.

\subsubsection{}\label{tate_twisted_jacquet}
We claim that
$\widehat H^0(\Gamma,\mathcal L_{N(E),\Psi})$ is either zero or an
irreducible representation of $D^\times$. Put $W=(\Pi_E)_{N(E),\Psi}$. When
$\tau_E$ is a principal series, Lemma~\ref{principal_tjm} gives
$$W\simeq(\theta\theta^\sigma)\times
(\theta\theta^{\sigma^2})\times(\theta^\sigma\theta^{\sigma^2}).$$
These are the three conjugates of
$\theta'=\theta^\sigma\theta^{\sigma^2}
=(\theta|_{F^\times}\circ{\rm Nr}_{E/F})\theta^{-1}$.
Thus Section~\ref{tate_iwahori} applies to $\theta'$,
which has the same minimal level as $\theta$.

When $\tau_E$ is cuspidal, $W$ is irreducible and cuspidal by
Proposition~\ref{speh_mirabolic_irr}. Since $\sigma={\rm Int}(b)\circ\sigma_0$,
we have $W^{\sigma_0}\simeq W^\sigma\simeq W$. Let $(K/E,\zeta)$ be the
admissible pair defining $W$. By
\cite[Theorem~2.3 and Proposition~2.4]{MR2138141}, there exists
$\widetilde\sigma\in{\rm Aut}_F(K)$ such that
$$\widetilde\sigma|_E=\sigma,\ \zeta^{\widetilde\sigma}=\zeta,\ \widetilde\sigma^3=1,$$
where the last equality follows from admissibility
of $(K, \zeta)$. If $K/E$ were
unramified, the unique subgroup of order $3$ in
${\rm Gal}(K/F)\simeq\mathbb Z/9\mathbb Z$ would fix $E$. Thus we have
$$\begin{tikzpicture}[baseline=(E.base),font=\large,inner sep=2.5pt,
    degree/.style={midway,font=\small,inner sep=1.2pt}]
  \node (K) at (0,1.15) {$K$};
  \node (L) at (-1.7,0) {$L'$};
  \node (E) at (1.7,0) {$E$};
  \node (F) at (0,-1.15) {$F$};
  \draw (K) -- node[degree,above left]  {$3$} (L);
  \draw (K) -- node[degree,above right] {$3$} (E);
  \draw (L) -- node[degree,below left]  {$3$} (F);
  \draw (E) -- node[degree,below right] {$3$} (F);
\end{tikzpicture}
,\ \ L'=K^{\langle\widetilde\sigma\rangle},\ \ K=L'\otimes_F E,$$
where $L'/F$ and $K/E$ are totally ramified and $K/L'$ is unramified.

Since $W$ is defined over $\mathcal K$, we have $W^\gamma\simeq W$ for
any $\gamma\in{\rm Gal}(\overline{\mathbb Q}_3/\mathcal K)$. Thus, by
uniqueness of the admissible pair up to $E$-isomorphism, there exists
$g\in{\rm Aut}_E(K)$ such that
$$\gamma(\zeta(x))=\zeta(g^{-1}(x)),\ x\in K^\times.$$
Define $\eta=\zeta|_{1+\mathfrak p_K}$. Since $\gamma$ fixes all roots
of unity of $p$-power order, we have $\eta^g=\eta$. If $g\neq1$,
then $[K:E]=3$ gives ${\rm Gal}(K/E)=\langle g\rangle$. Thus
$$\eta({\rm Nr}_{K/E}(x))=\eta(xg(x)g^2(x))=\eta(x)^3,\ x\in1+\mathfrak p_K.$$
Let $p^r$ be the order of $\eta$. Since $p\neq3$, we may choose
$a\in\mathbb Z$ such that $3a\equiv1\pmod{p^r}$. Hence
$$\eta=(\eta^a|_{1+\mathfrak p_E})\circ{\rm Nr}_{K/E}.$$
By the second condition of admissibility \cite[p.~686]{MR2138141},
$K/E$ is unramified, a contradiction. Thus $g=1$ and
$\gamma\circ\zeta=\zeta$ for all $\gamma$. Hence
$\zeta(K^\times)\subseteq\mathcal K^\times$. Since $\zeta|_{E^\times}=\omega_W$
is integral, $\zeta(K^\times)\subseteq\Lambda^\times$.
By Hilbert's Theorem~90, we have
$$\zeta|_{U_K}=\theta'\circ{\rm Nr}_{K/L'},\ \theta':U_{L'}\longrightarrow\Lambda^\times.$$
Extend $\theta'$ to $(L')^\times$ by setting $\theta'(\varpi_{L'})=1$.
By transitivity of norms, $(L',\theta')$ is admissible. Put
$\theta'_E=\theta'\circ{\rm Nr}_{K/L'}$. The unramified character
$\zeta(\theta'_E)^{-1}$ factors through ${\rm Nr}_{K/E}$ since $K/E$
is totally ramified. Hence
$$\zeta=(\theta'\circ{\rm Nr}_{K/L'})(\chi\circ{\rm Nr}_{K/E}),\ W\simeq(\chi\circ\det)\otimes\tau_{\theta'_E},$$
for some unramified character $\chi:E^\times\longrightarrow\Lambda^\times$.
Thus Lemma~\ref{tate_ramified_type} applies up to an unramified twist.
The actions of $\Gamma$ agree by uniqueness over $\mathcal K$.

In either case, let $\mathcal L_W$ be the induced lattice in $W$.
By exactness, $\mathcal L_{N(E),\Psi}$ is a submodule of
$W$ spanning $W$ over $\mathcal K$.
If $\mathcal L_{N(E),\Psi}$ is equal to $W$, then its Tate cohomology vanishes.
Otherwise, since $\mathcal L_W$ is finitely generated over
$\Lambda[{\rm GL}_3(E)]$, we may choose $k\in\mathbb Z$ minimal such that
$$3^k\mathcal L_W\subseteq\mathcal L_{N(E),\Psi}.$$
If the inclusion is strict, irreducibility of $\mathcal L_W/3\mathcal L_W$
gives $3^{k-1}\mathcal L_W\subseteq\mathcal L_{N(E),\Psi}$, contradicting the minimality of $k$.
Thus $\mathcal L_{N(E),\Psi}=3^k\mathcal L_W$, proving the assertion.
\subsubsection{}\label{tate_speh_subquotient}
We use the notation $\rho$ for the $D^\times$-representation $r_3(\tau)^{(3)}$.
\begin{lemma}\label{tate_speh_occurrence}
The
${\rm GL}_2(D)$-representation
${\rm Sp}(\rho)$ occurs as a subquotient of
$\widehat H^0(\Gamma,\mathcal L)$.
\end{lemma}
\begin{proof}
Put $\mathcal T=\widehat H^0(\Gamma,\mathcal L)$ and $A={\rm Sp}(\rho)$.
When $\tau_E$ is cuspidal, we have
$$r_{P(E)}(\Pi_E)\simeq\tau_E\nu_E^{-1/2}\boxtimes\tau_E\nu_E^{1/2}.$$
In the unramified case, by Lemma~\ref{principal_jacquet}, this is the
only term fixed by $\Gamma$, even modulo $3$, since the
$\theta^{\sigma^i}$ are distinct on $1+\mathfrak p_E$. The other six
terms form two $\Gamma$-orbits of order $3$ and hence do not
contribute to Tate cohomology
\cite[proof of Theorem~4.2.1]{MR5149843}.

In either case the lattice in the fixed term is unique up to homothety,
since its reduction is irreducible. By Lemma~\ref{tate_ramified_type},
Section~\ref{tate_iwahori} and the K\"unneth formula
\cite[(6.3)]{MR5149843}, we get
$$\widehat H^0(\Gamma,r_{P(E)}(\mathcal L))\simeq
\rho\,\overline\nu_D^{-3/2}\boxtimes\rho\,\overline\nu_D^{3/2},$$
since $\nu_E|_{D^\times}=\nu_D^3$.
Note that $\delta_{P(E)}|_{M_D}=\delta_{P_D}^3$ and $\overline\nu_D^2=1$.
Using \eqref{tate_coinvariants}, we get
$$r_{P_D}(\mathcal T)\simeq\overline\delta_{P_D}\otimes
\widehat H^0(\Gamma,r_{P(E)}(\mathcal L))\simeq
\rho\,\overline\nu_D^{-1/2}\boxtimes\rho\,\overline\nu_D^{1/2}
\simeq r_{P_D}(A),$$
where the last isomorphism follows from
\cite[Proposition~7.16]{MR3178433}. Thus, by Frobenius reciprocity,
we have a non-zero map
$$f:\mathcal T\longrightarrow I=\rho\,\overline\nu_D^{-1/2}
\times\rho\,\overline\nu_D^{1/2}.$$

Put $q=q_F$. If $q\equiv-1\pmod 3$, the two inducing representations have
distinct central characters. Thus $r_{P_D}(A)$ occurs with multiplicity
one in $r_{P_D}(I)$ by the geometric lemma. Since it is also a quotient
of $r_{P_D}(f(\mathcal T))$, we get that $A\subseteq f(\mathcal T)$.

Assume that $q\equiv1\pmod 3$. Put $q(\rho)=q$ in the
totally ramified case and $q(\rho)=q^3$ in the unramified case.
Let $e(\rho)$ be the least integer $n>1$ such that
$\sum_{i=0}^{n-1}q(\rho)^i=0$ in $k$.
Then $q(\rho)=1$ in $k$ and $e(\rho)=3$. Thus $I$ has no cuspidal
subquotient \cite[(5.2), (5.3), (5.9) and Corollary~6.13]{MR3178433}.
Since $r_{P_D}(I/A)$
has length one, $I/A$ is irreducible. Put $\psi'=\overline\psi_D^{\,3}$.
If $f(\mathcal T)\not\subseteq A$, by exactness and
\eqref{tate_coinvariants}, we get a surjection
$$\mathcal T_{N_D,\psi'}\simeq
\widehat H^0(\Gamma,\mathcal L_{N(E),\Psi})
\twoheadrightarrow (I/A)_{N_D,\psi'}.$$
By Section~\ref{tate_twisted_jacquet}, the left hand side is zero or
irreducible. Thus it suffices to show that
$(I/A)_{N_D,\psi'}$ is non-zero and reducible.

We have the exact sequence
$$0\rightarrow A_{N_D,\psi'}\rightarrow
{\rm Sym}^2\rho\oplus\wedge^2\rho\rightarrow
(I/A)_{N_D,\psi'}\rightarrow0.$$
Let $h$ be the multiplicity in Theorem~\ref{thm: main-theorem-d-is-3}.
For a stable lattice $L_0$ in $\tau$, put
$$\mathcal A={\rm Sp}(\tau)\cap(L_0\nu_D^{-1/2}\times L_0\nu_D^{1/2}).$$
By exactness, $\mathcal A_{N_D,\psi_D}\subset L_0\otimes L_0$ is a lattice.
Reducing modulo $3$ and taking the Frobenius twist, we get
$$(A_{N_D,\psi'})^{\rm ss}\simeq
\bigl((\omega_\rho\circ{\rm Nr}_{D/F})\otimes\rho^\vee\bigr)^{\oplus h}.$$
The choice of $q^{1/2}$ does not affect the diagonal action.

Twisting $\tau$ if necessary, we may assume that $\omega_\tau$ is
trivial on $1+\mathfrak p_F$, since $p\neq3$. As $\dim\rho>3$ by
Sections~\ref{tate_ramified_pair} and \ref{tate_unramified_pair},
we may take $j\geq1$ maximal such that $\rho$ is non-trivial on $U_D^j$.

Fix a uniformiser $\varpi_D$ normalising $E$ and
let $\alpha$ be its action on $k_D$ by conjugation. Identify the characters of
$U_D^j/U_D^{j+1}$ with $k_D$ via $1+x\varpi_D^j\mapsto\overline x$
and the trace pairing. Let $\Omega$ be the set of characters occurring
in $\rho$. Since $\omega_\rho\circ{\rm Nr}_{D/F}$ is trivial on
$U_D^1$, those occurring in $A_{N_D,\psi'}$ are given by $-\Omega$.
Put $N={\rm Nr}_{k_D/k_F}$. By Clifford theory, $\Omega$ is a single
orbit under
$$a\mapsto\alpha(a),\ a\mapsto a\,t/\alpha^j(t),\ t\in k_D^\times.$$
Thus $N(a)=u\neq0$ for all $a\in\Omega$.

Fix $a\in\Omega$. If $a$ occurs with multiplicity greater than one,
take $b=a$. Then $2a\notin-\Omega$, since $N(2a)=8u\neq-u$.
Otherwise $|\Omega|=\dim\rho>3$. Thus $3\nmid j$ and, by
Hilbert's Theorem~90, $\Omega=a\ker N$. Choose
$c\in\Omega\setminus a\mu_3(k_F)$. As $q\equiv1\pmod 3$, we have
$$\sum_{\zeta\in\mu_3(k_F)}N(a+\zeta c)=3(N(a)+N(c))=6u\neq-3u.$$
Hence we can take $b=\zeta c$ such that $a+b\notin-\Omega$.

In either case, $a+b$ occurs in both ${\rm Sym}^2\rho$ and
$\wedge^2\rho$ and does not occur in $A_{N_D,\psi'}$. Hence the
images of the two summands in $(I/A)_{N_D,\psi'}$ have distinct
non-zero $(a+b)$-character spaces. Thus $(I/A)_{N_D,\psi'}$ is
reducible and $f(\mathcal T)=A$. This proves the lemma.
\end{proof}

\begin{theorem}
Let $D$ be a cubic division algebra over a non-Archimedean local
field $F$ of characteristic $p\neq3$.
Let $\tau$ be an irreducible smooth complex representation of
$D^\times$ with $\dim\tau>1$. Then the representation
${\rm Sp}(\tau)_{N_D,\psi_D}$ is irreducible.
\end{theorem}
\begin{proof}
Twisting $\tau$ if necessary, we may assume that $\tau$ is minimal
among its character twists and that $\omega_\tau$ is of finite order.
If $\tau$ is of depth zero, the result follows from
\cite[Proposition~4.7]{sheth-nadimpalli}, since in this case
$\dim\tau=3$ and $\wedge^2\tau\simeq(\det\tau)\otimes\tau^\vee$.

Assume that $\tau$ is of positive depth. Fix an isomorphism
$\mathbb C\simeq\overline{\mathbb Q}_3$. Then $\tau$ and ${\rm Sp}(\tau)$
are integral. We also denote by $r_3$ the reduction modulo the maximal
ideal of $\overline{\mathbb Z}_3$. Since $p\neq3$, $\tau$ is given
by one of the two admissible pairs considered above
\cite[Parametrization Theorem, Section~6.1]{MR2848585}.
The $3$-primary part of $\theta$ extends to $\widetilde J_F$ by
letting $J_F^1$ act trivially. Since it reduces to $1$, removing it
does not change $r_3(\tau)$ and hence $r_3({\rm Sp}(\tau))$ by
\cite[Proposition~1.10]{MR3639599}.

Put $\rho=r_3(\tau)^{(3)}$ and $\psi'=\overline\psi_D^{\,3}$.
Applying Lemma~\ref{tate_speh_occurrence} to the resulting
$\Lambda^\times$-valued pair and using \eqref{tate_coinvariants},
we get by exactness that ${\rm Sp}(\rho)_{N_D,\psi'}$ is a
subquotient of $\widehat H^0(\Gamma,\mathcal L_{N(E),\Psi})$,
which is zero or irreducible by Section~\ref{tate_twisted_jacquet}.
As in the proof of the lemma, ${\rm Sp}(\rho)_{N_D,\psi'}$ has
length $h$, where $h>0$ is the multiplicity for $\tau$ in
Theorem~\ref{thm: main-theorem-d-is-3}. Thus $h=1$.
\end{proof}

\section{The global case}\label{global_case}
\subsection{}\label{global_speh}
Let $F$ be a number field and let $\mathbb{A}_F$ be the ring of
ad\`eles of $F$. Let $\psi_0$ be a non-trivial additive character of
$\mathbb{A}_F$ which is trivial on $F$. Let $N$ be the unipotent radical
of the standard parabolic subgroup of ${\rm GL}_6$ of type $(3,3)$,
and let $\psi$ be the character of $N(\mathbb{A}_F)$ defined by
$$\psi(n(X))=\psi_0({\rm Tr}(X)),\ n(X)=\begin{pmatrix}I_3&X\\0&I_3\end{pmatrix},\ X\in M_{3\times 3}(\mathbb{A}_F).$$
We write $\psi=\prod_v\psi_v$.
Let $|\ |_{\mathbb{A}_F}:\mathbb{A}_F^\times\rightarrow\mathbb{R}_{>0}$
be the norm on the id\`eles of $F$.
Let $\sigma=\otimes'_v\sigma_v$ be a cuspidal automorphic representation
of ${\rm GL}_3(\mathbb{A}_F)$ with central character $\omega_\sigma$.
We may assume that $\sigma$ is unitary, since twisting $\sigma$ by an
id\`ele class character $\chi$ twists both sides of
Theorem~\ref{global_tjm_theorem} by $\chi^2\circ{\rm det}$.
At infinity we work with $(\mathfrak g,K)$-modules of $K$-finite vectors for the standard
maximal compact subgroup $K$. Following M\oe glin--Waldspurger
\cite{le_spectre}, we set
$$I(\sigma,s)=\sigma|{\rm det}|_{\mathbb{A}_F}^{s/2}
\times\sigma|{\rm det}|_{\mathbb{A}_F}^{-s/2}.$$
Let $u(\sigma,2)$ be the unique irreducible quotient of $I(\sigma,1)$.
The representation $u(\sigma,2)$ occurs in the discrete spectrum
of ${\rm GL}_6(\mathbb{A}_F)$ with multiplicity one, and $u(\sigma,2)$
can be realised as the space of residues of the Eisenstein series
$E(g,\phi_s)$ associated with sections $\phi_s\in I(\sigma,s)$ at $s=1$.
In particular, we will need the property that
\begin{equation}\label{global_speh_local}
    u(\sigma,2)_v\simeq u(\sigma_v,2).
\end{equation}
Here, for an irreducible unitary generic representation $\sigma_v$,
we denote by $u(\sigma_v,2)$ the unique irreducible quotient of
$\sigma_v\nu_{F_v}^{1/2}\times\sigma_v\nu_{F_v}^{-1/2}$, where
$\nu_{F_v}=|{\rm det}|_{F_v}$.

\subsubsection{}\label{global_coefficient}
For $\varphi\in u(\sigma,2)$, we define
the $\psi$-Fourier coefficient
\begin{equation}\label{global_fourier_integral}
    \varphi_{N,\psi}(g)
    =\int_{N(\mathbb{A}_F)/N(F)}\varphi\left(n\begin{pmatrix}g&0\\0&g
       \end{pmatrix}\right)\psi^{-1}(n)\,dn,\ g\in {\rm GL}_3(\mathbb{A}_F).
\end{equation}
Let $J(\sigma)$ be the space of all such functions $\varphi_{N,\psi}$.
At each finite place $v$, ${\rm GL}_3(F_v)$ acts on $J(\sigma)$ by right
translation. The central character of $J(\sigma)$ is $\omega_\sigma^2$.
We will show the following theorem.
\begin{theorem}\label{global_tjm_theorem}
The ${\rm GL}_3(\mathbb{A}_F)$-representation
$J(\sigma)$ is isomorphic to the cuspidal automorphic
representation $\sigma^\vee\otimes(\omega_\sigma\circ{\rm det})$.
\end{theorem}

\subsubsection{}\label{global_nonvanishing}
By \cite[Theorem~5.6]{fourier_auto_forms}, the maximal partition
in the Whittaker support of $u(\sigma,2)$ is $(3,3)$. The nilpotent
orbit associated with $(N,\psi)$ corresponds to the partition
$(2,2,2)$, since the matrix $\left(\begin{smallmatrix}0&0\\I_3&0\end{smallmatrix}\right)$
has rank $3$ and its square is zero. This orbit is contained in the closure of the orbit
associated with $(3,3)$. Hence, by
\cite[Corollary~1.6]{ggs_whittaker_support}, we have
$\varphi_{N,\psi}(1)\neq0$ for some $\varphi\in u(\sigma,2)$.

\subsection{}\label{global_automorphy}
To prove the automorphy of $\varphi_{N,\psi}$, it remains to prove
finiteness under the centre at infinity. The other conditions follow
by a change of variables and the compactness of $N(\mathbb{A}_F)/N(F)$.

Let $\mathfrak g$ be a complex reductive
Lie algebra identified with its
dual by a non-degenerate invariant symmetric pairing
$\langle\, ,\,\rangle$. Consider an $\mathfrak{sl}_2$-triple $(X,H,Y)$ in $\mathfrak g$.
Let $\mathfrak g_X$ be the centraliser of $X$. Let
$$\mathfrak g_k=\{Z\in\mathfrak g:[H,Z]=kZ\},\ k\in\mathbb Z,$$
and set $\mathfrak n=\bigoplus_{k\geq2}\mathfrak g_k$.
We assume that $\mathfrak g_1=0$. Let $\chi:\mathfrak n
\rightarrow\mathbb C$ be the character $\chi(Z)=\langle Y,Z\rangle$.
Let $I$ be a two-sided ideal of $U=U(\mathfrak g)$ such that
$Z(U)$ acts by scalars on $U/I$. Put $Q=U/(I+\mathfrak n_\chi U)$,
where $\mathfrak n_\chi U$ is the right ideal generated by
$Z-\chi(Z)1$, $Z\in\mathfrak n$.
We set $W=Q^{{\rm ad}\mathfrak n}$. Assigning degree $2-i$ to
the elements of $\mathfrak g_i$, we get the Kazhdan filtration on
$U$ and hence on $Q$ and $W$.
Set $S_Y=Y+\mathfrak g_X$, the Slodowy slice associated with $Y$.
Let $J={\rm gr}_{\rm PBW}I$ be the graded ideal in
$\mathbb C[\mathfrak g]$ for the PBW filtration.
Applying \cite[Theorem~4.1.4(i) and its proof]{MR2515934} to the
bimodule $U/I$, we get that ${\rm gr}(W)$ is a finitely generated
commutative algebra and
\begin{equation}\label{global_slice}
    {\rm gr}(W)_{\rm red}\simeq\mathbb C[S_Y\cap V(J)].
\end{equation}
Here we use the anti-involution $Z\mapsto-Z$ to pass to right
ideals. The centre of $\mathfrak g$ acts by scalars, so we may
apply the semisimple case. See also
\cite[Theorem~4.1]{gan_ginzburg_quan_slod_slic}.

\subsubsection{}\label{global_real_slice}
Let $v$ be a real place of $F$. In our case, $\mathfrak g=\mathfrak{gl}_6(\mathbb C)$ and
$$X=\begin{pmatrix}0&I_3\\0&0\end{pmatrix},\ H=\begin{pmatrix}I_3&0\\0&-I_3\end{pmatrix},\ Y=\begin{pmatrix}0&0\\I_3&0\end{pmatrix}.$$
We take $I$ to be the annihilator ideal of $u(\sigma_v,2)$ and
scale the pairing $\langle\ \rangle$ on $\mathfrak{g}$,
if necessary, and assume that  $\chi=d\psi_v$.
By \cite[proof of Theorem~4]{arch_speh_supp},
$V(J)$ is equal to $\overline{\mathcal O}_{3,3}$, where
$\mathcal O_{3,3}$ is the nilpotent orbit associated with the
partition $(3,3)$. Its closure consists of the matrices in
$\mathfrak{gl}_6$ whose cube is zero. The affine space $S_Y$ is equal to
$$\left\{X(A,B)=\begin{pmatrix}A&B\\I_3&A\end{pmatrix}:
A,B\in{\rm M}_{3\times3}(\mathbb C)\right\}.$$
The lower left block of $X(A,B)^3$ is equal to 
$3A^2+B$. Hence,
the equality  
$X(A,B)^3=0$ is equivalent to $B=-3A^2$ and $A^3=0$.
Thus, the map $X(A,B)\mapsto A$ identifies $S_Y\cap V(J)$,
as a reduced variety, with the nilpotent cone $\mathcal N_3$ of
$\mathfrak{gl}_3$.
For $(4,4)$ blocks in ${\rm GL}_8$, $A$ does not determine $B$,
since $X(0,B)^4=0$ whenever $B^2=0$.

\subsubsection{}\label{global_centre}
Let $\mathfrak m_0$ be the diagonal copy of $\mathfrak{gl}_3$ in
$\mathfrak{gl}_6$. Since the above identification is equivariant and
the regular nilpotent orbit is dense in $\mathcal N_3$,
$({\rm gr}W)^{{\rm ad}\mathfrak m_0}$ is one-dimensional modulo
its nilradical. By reductivity this algebra is finitely generated
and equals ${\rm gr}(W^{{\rm ad}\mathfrak m_0})$. Thus
$W^{{\rm ad}\mathfrak m_0}$ is finite dimensional. It contains
the image of $Z(U(\mathfrak m_0))$, since $\mathfrak m_0$
stabilises $\chi$.

Let $R$ denote right translation. Differentiating
\eqref{global_fourier_integral}, we get
$$(R(Zu)\varphi)_{N,\psi}=\chi(Z)(R(u)\varphi)_{N,\psi},\ Z\in\mathfrak n,\ u\in U.$$
Thus $u\mapsto(R(u)\varphi)_{N,\psi}$ factors through $Q$.
Since $R(z)\varphi_{N,\psi}=(R(z)\varphi)_{N,\psi}$ for
$z\in Z(U(\mathfrak m_0))$, $\varphi_{N,\psi}$ is $Z(U(\mathfrak m_0))$-finite.

At a complex place we have two copies of $\mathfrak{gl}_6(\mathbb C)$
and $d\psi_v$ is a non-zero multiple of the trace on each copy of
$\mathfrak n$. The annihilator variety is
$\overline{\mathcal O}_{3,3}\times\overline{\mathcal O}_{3,3}$
\cite[Section~5]{MR3029948}, \cite[proof of Theorem~4]{arch_speh_supp}.
The same argument applies with $\mathcal N_3\times\mathcal N_3$
in place of $\mathcal N_3$.

\begin{proof}[Proof of Theorem~\ref{global_tjm_theorem}]
The space $J(\sigma)$ is non-zero and is contained in the space
of automorphic forms on ${\rm GL}_3(\mathbb{A}_F)$. Let
$\tau=\sigma^\vee\otimes(\omega_\sigma\circ{\rm det})$.
At almost all finite places $v$, we have
$\sigma_v=\chi_1\times\chi_2\times\chi_3$ for unramified characters
$\chi_i$ of $F_v^\times$. Then
$u(\sigma_v,2)\simeq(\chi_1\circ{\rm det}_2)\times
(\chi_2\circ{\rm det}_2)\times(\chi_3\circ{\rm det}_2)$
by \cite[Section~2.2]{arch_speh_supp}. Thus, by Lemma~\ref{principal_tjm},
$$u(\sigma_v,2)_{N(F_v),\psi_v}\simeq
(\chi_1\chi_2)\times(\chi_1\chi_3)\times(\chi_2\chi_3)
\simeq\tau_v,$$
since $\omega_{\sigma_v}=\chi_1\chi_2\chi_3$.

Consider the decomposition of the space of automorphic forms with
central character $\omega_\sigma^2$ according to cuspidal support
\cite[III.2.6]{spectral_decompo_moeglin_walds}. Let $\pi$ be an
irreducible subquotient of a non-zero projection of $J(\sigma)$
onto one of these summands. Since the Fourier coefficient factors
through the local twisted Jacquet module at $v$, $J(\sigma)$ is a
quotient of a direct sum of copies of $\tau_v$ as a representation
of ${\rm GL}_3(F_v)$. Hence $\pi_v\simeq\tau_v$ for almost all places $v$.
By the generalised strong multiplicity one theorem of Jacquet
and Shalika \cite[Theorem~4.4]{jacquet_shalika_euler},
$\pi$ and $\tau$ have the same cuspidal support. Since $\tau$
is cuspidal, $J(\sigma)$ is contained in the $\tau$-isotypic
subspace of the space of cuspidal automorphic forms. By multiplicity one, this subspace is irreducible.
Since $J(\sigma)$ is non-zero, we conclude that
$$J(\sigma)\simeq\sigma^\vee\otimes(\omega_\sigma\circ{\rm det}).$$
\end{proof}

        \bibliographystyle{amsalpha}
\bibliography{biblio}
\end{document}